\documentclass[11pt,reqno]{amsart}

\usepackage{esint}
\usepackage{comment}
\usepackage{amsmath}
\usepackage{amsthm}
\usepackage{mathrsfs}
\usepackage{graphicx}
\usepackage{mathtools}
\usepackage{amsfonts}
\usepackage{amssymb}
\usepackage[T1]{fontenc}
\usepackage{hyperref}
\usepackage[margin=1 in]{geometry}
\usepackage{enumerate}
\usepackage{cite}
\usepackage[normalem]{ulem}
\usepackage{tikz}
\usepackage{tikz-cd}
\usepackage{xcolor}
\usetikzlibrary{matrix,arrows,positioning,automata}
  \usepackage{cancel}
\usepackage{dsfont}

  \usepackage{scalerel,stackengine}
\stackMath
\newcommand\reallywidehat[1]{%
\savestack{\tmpbox}{\stretchto{%
  \scaleto{%
    \scalerel*[\widthof{\ensuremath{#1}}]{\kern-.6pt\bigwedge\kern-.6pt}%
    {\rule[-\textheight/2]{1ex}{\textheight}}%WIDTH-LIMITED BIG WEDGE
  }{\textheight}% 
}{0.5ex}}%
\stackon[1pt]{#1}{\tmpbox}%
}

\newcommand{\N}{\mathbb N}
\newcommand{\R}{\mathbb R}
\def\E{\mathbb E}

\newcommand{\bP}{\mathbb{P}}

\newcommand{\bx}{\bm{x}}

\newcommand{\bu}{\bm{u}}
\newcommand{\bv}{\bm{v}}
\newcommand{\bg}{\bm{g}}
\newcommand{\bX}{\boldsymbol X}
\newcommand{\balpha}{\boldsymbol{\alpha}}
\newcommand{\st}{\text{st}}
\newcommand{\bphi}{\boldsymbol \phi}
\def\XXint#1#2#3{{\setbox0=\hbox{$#1{#2#3}{\int}$}
\vcenter{\hbox{$#2#3$}}\kern-.5\wd0}}

\newtheorem{thm}{Theorem}[section]
\newtheorem{lem}[thm]{Lemma}

\newtheorem{prop}[thm]{Proposition}
\newtheorem{assumption}[thm]{Assumption}
\theoremstyle{definition}
\newtheorem{defn}[thm]{Definition}
\newtheorem{rmk}[thm]{Remark}

\newtheorem{conj}[thm]{Conjecture}

\numberwithin{equation}{section}

\def\smallnegint{\mathop{\int\mkern-13mu
        \raise.5ex\hbox{${\scriptscriptstyle\diagup}$}}\nolimits}
\def\ds{\displaystyle}

\def\bx{{\boldsymbol x}}

\def\ssetminus{\,\raise.4ex\hbox{$\scriptstyle\setminus$}\,}

\newcommand{\be}{\begin{equation}}
\newcommand{\ee}{\end{equation}}

\newcommand{\bc}{\begin{case}}
\newcommand{\ec}{\end{cases}}
\newcommand{\bs}{\begin{split}}
\newcommand{\es}{\end{split}}

\newcommand{\norm}[1]{\left\Vert#1\right\Vert}

\newcommand{\bm}[1]{\boldsymbol #1}

\renewcommand{\d}{d}

\newcommand{\Rd}{{\mathbb{R}^\d}}

\renewcommand{\tilde}{\widetilde}

\newcommand{\steq}{\geq^{\mathrm{st}}}

\def \be {\begin{equation}}
\def \ee {\end{equation}}

\def \E {\mathbb{E}}

\def \R {\mathbb{R}}

\def\red{\textcolor{red}}

\renewcommand{\tilde}{\widetilde}

\newcommand{\cC}{\mathcal{C}}
\newcommand{\cV}{\mathcal{V}}

\newcommand{\cT}{\mathcal{T}}

\def\red{\textcolor{red}}

\newcommand{\cU}{\mathcal{U}}

\newcommand{\trip}[1]{{\left\vert\kern-0.25ex\left\vert\kern-0.25ex\left\vert #1 
    \right\vert\kern-0.25ex\right\vert\kern-0.25ex\right\vert}}
\newcommand{\bY}{\bm Y}
\newcommand{\cO}{\mathcal{O}}
\newcommand{\cP}{\mathcal{P}}

\newcommand{\bZ}{\bm Z}

\newcommand{\ov}{\overline}

\newcommand{\bd}{\mathbf{d}}
\newcommand{\cA}{\mathcal{A}}

\newcommand{\cG}{\mathcal{G}}

\newcommand{\cF}{\mathcal{F}}
\newcommand{\cL}{\mathcal{L}}

\newcommand{\EE}{{\mathbb E}}
\newcommand{\NN}{{\mathbb N}}

\newcommand{\RR}{{\mathbb R}}

\newcommand{\cadlag}{}% To make sure that \cadlag isn't already defined    
\def\cadlag/{c\`adl\`ag}

\newcommand{\del}{\partial}

\newcommand{\eps}{\varepsilon}

\newcommand{\Id}{\on{Id}}
\newcommand{\ind}{\mathbf{1}}

\newcommand{\oline}[1]{\overline{#1}}

\newcommand{\wt}{\widetilde}

\newcommand{\mcl}{\mathcal}
\newcommand{\mbb}{\mathbb}
\newcommand{\mbf}{\mathbf}
\newcommand{\on}{\operatorname}

\begin{document}

\title[Selection for submodular potential MFG]{A selection principle for submodular potential mean field games}

\author[S. Daudin]{Samuel Daudin}
\address{(S. Daudin) Université Paris Cité and Sorbonne Université, CNRS, LJLL, F-75005 Paris, France
}\email{samuel.daudin@u-pariscite.fr
}

\author[J. Jackson]{Joe Jackson}
\address{(J. Jackson) The University of Chicago, Eckhart Hall, 5734 S University Ave, Chicago, IL 60637, USA}
\email{jsjackson@uchicago.edu}

\author[B. Seeger]{Benjamin Seeger}
\address{(B. Seeger) University of North Carolina at Chapel Hill\\
318 Hanes Hall, CB \#3260\\
Chapel Hill, NC 27599-3260}
\email{bseeger@unc.edu}

\thanks{J. Jackson was supported by the NSF under Grant No. DMS2302703. B. Seeger was supported by the NSF grants DMS-2437066 and DMS-2604637.}

\maketitle

\begin{abstract}
    We study a general class of mean field games (MFGs) with idiosyncratic noise. It is well-known that, if the cost functionals are not monotone, then the MFG may admit multiple equilibria, even if equilibria for the corresponding finite-player games are unique. This leads to a natural question: do the equilibria for the finite player games have a limit as the number of players tends to infinity, and, if so, which MFG equilibrium is selected in the limit? While a general answer to this question seems difficult to obtain, it is tempting to conjecture for potential MFGs, that is, MFGs whose equilibria are the critical points of a corresponding mean field control (MFC) problem, that only the minimizers of the MFC problem arise in the limit. In this paper, we verify the conjecture for a class of submodular potential MFGs, at least for a generic set of initial conditions.
\end{abstract}

\setcounter{tocdepth}{1}
\tableofcontents

\section{Introduction}

This paper is concerned with the theory of mean field games (MFGs), which aims to describe the asymptotic behavior of symmetric $N$-player games as $N$ tends to infinity. Since the introduction of MFGs by Lasry and Lions \cite{lasrylions2006a, lasrylions2006b, lasrylions2007}, and, independently, by Caines, Huang, and Malham\'e \cite{Huang2003, Huang2006}, significant effort has been devoted to the convergence problem: in what precise sense do $N$-player games converge to their mean field limits?

Roughly speaking, prior work on the convergence problem has been focused on two distinct regimes. For monotone MFGs or games set on a short enough time horizon, MFG equilibria are unique and stable, and it is possible to establish quantitative convergence results. Such results can be derived via an analysis of an infinite-dimensional partial differential equation called the master equation, as in the pioneering work \cite{cdll}, or by stochastic-analytic arguments, as in \cite{LauTan}.

On the other hand, for non-monotone MFGs, equilibria are in general not unique, so quantitative convergence results like those available in the monotone regime are generally out of reach. Nevertheless, powerful compactness methods have been developed \cite{lacker2014, Lacker2020, Dje:23-aap, Dje:23-esaim}, which allow one to prove that, very roughly speaking, (the empirical measures of) the $N$-player equilibria are tight, and their limit points are weak equilibria for the MFG. The precise definition of weak equilibria is quite subtle, and depends on the model under consideration. 

Conversely, it has also been shown in some settings that \textit{any} weak equilibrium can arise as the limit as $N \to \infty$ of a sequence of $\eps_N$-Nash equilibria for the $N$-player games, for some $\eps_N \to 0$. In other words, the compactness-based approaches to the MFG limit theory have shown, in various levels of generality, that
\begin{align} \label{conv.comp}
    \Big\{ \text{weak equilibria of the MFG} \Big\} = \Big\{ \text{limit points of $N$-player $\eps_N$-Nash equilibria as $N \to \infty$} \Big\}.
\end{align}

In some sense, \eqref{conv.comp} gives a complete (albeit non-quantitative) answer to the convergence problem. However, it leaves open the following natural question: if we focus on the \textit{true} $N$-player equilibria (which in many settings are unique), is it still the case that all of the MFG equilibria can arise as limit points, or is it possible that one or more of the MFG equilibria are \textit{selected} by limits of the $N$-player equilibria as $N \to \infty$?

Obtaining a general answer to this question seems rather difficult, since it is not clear even how to guess which equilibria might arise as limits. However, when one focuses on \textit{potential} MFGs, i.e., MFGs whose equilibria are the critical points of a corresponding mean field control (MFC) problem, a natural guess arises. In particular, the minimizers of this corresponding MFC problem play an important role for the MFG, and so it is tempting to conjecture that these minimizers are selected by the corresponding $N$-player games. Let us note that similar observations have been made for the related question of selecting MFG equilibria by vanishing common noise; see for example \cite{DelarueTchuendom, CecchinDelarueSelection}. For the convergence problem discussed here, the key difficulty is that an analysis of the $N$-dimensional systems describing trajectories for the $N$-player equilibria requires a general stability theory that scales well as $N \to \infty$. Such a theory is at present unavailable, though see the recent progress in this direction in monotone regimes \cite{CirRed, CirJacRed}.

Nevertheless, this conjecture has been verified in several situations. Cecchin, Dai Pra, Fischer, and Pelino \cite{cecchin_daipra_fischer_pelino} considered a particular example of a $2$-state potential game, in which the MFG equilibria can be explicitly characterized upon solving a forward-backward system of ODEs. They show directly that the $N$-player game limit indeed agrees with the MFC minimizer. A similar analysis was carried out by Delarue and Tchuendom for a particular one-dimensional linear-quadratic game \cite{DelarueTchuendom}. Recently the conjecture was verified for a class of linear-quadratic potential MFGs by Cecchin and Dianetti in \cite{CecchinDianetti}. The $N$-player game in that setting has a particular structure, and, indeed, itself has a corresponding finite-dimensional potential, which leads to the characterization of the limiting equilibrium. A similar approach is taken in another recent work of Guo, Wang, and Zhang \cite{guo_meng_zhang} for a class of $\alpha$-potential mean field games.

 The purpose of our work is to prove the conjecture for \textit{submodular} potential MFGs, at least for generic initial conditions. In contrast to previous progress on this conjecture, which either consisted of direct computations for settings with reduced dimension, or else relied on a particular potential structure of the $N$-player game, our analysis here leverages stability estimates for the relevant finite-dimensional PDE systems describing the $N$-player game and $N$-player control problems (see Proposition \ref{prop.mainest} below). 
 
 In the remainder of this section, we set up the particular potential MFG of interest, describe the notion of genericity, introduce the submodularity assumption, and state our main result.

\subsection{MFC and potential MFG}

We fix throughout the paper a dimension $d \in \N$, a time horizon $T > 0$ and a parameter $\gamma \in (0,1)$. The data for our MFG consists of three functions
\begin{align*}
    L : \R^d \times \R^d \to \R, \quad F,G : \R^d \times \cP_2(\R^d)\to \R.
\end{align*}
Here $\cP_2(\R^d)$ denotes the Wasserstein space of probability measures on $\R^d$ with finite second moment. As usual, we define a Hamiltonian $H : \R^d \times \R^d \to \R$ from the Lagrangian $L$ via 
\begin{align*}
    H(x,p) = \sup_{a \in \R^d} \Big\{ - L(x,a) - a \cdot p \Big\}.
\end{align*}
We assume that the functions $F$ and $G$ both derive from a potential, i.e. there exist functions $\cF, \cG : \cP_2(\R^d) \to \R$ such that 
\begin{align*}
    F(x,m) = \frac{\delta \cF}{\delta m}(m,x), \quad G(x,m) = \frac{\delta \cG}{\delta m}(m,x). 
\end{align*}
Here $\frac{\delta \cF}{\delta m}$ denotes the linear derivative of $\cF$, see e.g. \cite{CarmonaDelarue_book_I} or \cite{cdll} for the definition and basic properties. Precise assumptions on $L$, $\cF$, and $\cG$ will be made below in Assumptions \ref{assump.regularity} and \ref{assump.submodular}. 

We consider the mean field control problem whose value function $\cU : [0,T] \times \cP_2(\R^d) \to \R$ reads 
\begin{align} \label{def.cU}
    \cU(t_0,m_0) = \inf_{(m,\alpha)} \bigg\{ \int_{t_0}^T \int_{\R^d} L\big(x, \alpha(t,x) \big) m_t(dx) dt + \int_{t_0}^T \cF(m_t) dt + \cG(m_T) \bigg\}, 
\end{align}
where the infimum is taken over all pairs $(m,\alpha)$ such that $m \in C\big([t_0,T]; \cP_2(\R^d)\big)$, $\alpha : [t_0,T] \times \R^d \to \R^d$ is a measurable function satisfying
\begin{align*}
    \int_{t_0}^T \int_{\R^d} |\alpha(t,x)|^2 m_t(dx) dt < \infty, 
\end{align*}
and the equation 
\begin{align*}
    \partial_t m = \Delta m - \text{div}\big(m\alpha\big) \text{ in } (t_0,T) \times \R^d, \quad m_{t_0} = m_0
\end{align*}
is satisfied in the sense of distributions. We recall that, under mild conditions on the data (in particular under Assumption \ref{assump.regularity} below), the following holds: if $(m,\alpha)$ is any optimizer for the MFC problem started from $(t_0,m_0)$, then there is a unique "multiplier" $u : [t_0,T] \times \R^d \to \R$ such that 
\begin{align*}
    \alpha(t,x) = - D_p H\big(x, Du(t,x) \big), 
\end{align*}
where the pair $(m,u) \in C\big([t_0,T] ; \cP_2(\R^d)\big) \times C^{1,2}\big([t_0,T] \times \R^d\big)$ solves the MFG system 
\begin{align} \label{mfg}
    \begin{cases}
      \ds   - \partial_t u - \Delta u + H(x,Du) = F(x,m_t), \quad (t,x) \in (t_0,T) \times \R^d, 
      \vspace{.2cm}   \\
       \ds  \partial_t m = \Delta m + \text{div}\big( D_pH(x,Du) m \big), \quad (t,x) \in (t_0,T) \times \R^d, 
     \vspace{.2cm}   \\
       \ds  u(T,x) = G(x,m_T), \quad x \in \R^d, \quad m_{t_0} = m_0. 
    \end{cases}
\end{align}
As a consequence, if $(m,\alpha)$ is an optimizer for the problem \eqref{def.cU}, then $m$ is also an equilibrium for a corresponding potential mean field game. In this MFG, a curve $m \in C\big([t_0,T] ; \cP_2(\R^d)\big)$ is fixed, and a representative player faces the optimization problem
\begin{align} \label{def.finitedimcontrol}
    \inf_{\alpha} \E\bigg[ \int_{t_0}^T \bigg( L\big(X_t,\alpha(t,X_t) \big) + F\big(X_t, m_t \big) \bigg) dt + G\big(X_T, m_T\big) \bigg], 
\end{align}
subject to 
\begin{align} \label{def.finitedimcontrol2}
    dX_t = \alpha(t,X_t) + \sqrt{2} dW_t, \quad t_0 \leq t \leq T, \quad X_{t_0} \sim m_0.
\end{align}
An equilibrium is a curve $m$ such that for some optimizer $\alpha$ for the stochastic control problem in \eqref{def.finitedimcontrol}, \eqref{def.finitedimcontrol2}, the fixed point relation
\begin{align*}
    m_t = \cL(X_t), \quad t_0 \leq t \leq T
\end{align*}
is satisfied. We refer to \cite{CarmonaDelarue_book_I, CarmonaDelarue_book_II, cardaliaguetporretta-cetraro} for an introduction to mean field game theory, and to \cite{GraberPotential} for a recent discussion of potential mean field games.  

When $\cF$ and $\cG$ are convex, i.e. $F$ and $G$ are ``Lasry-Lions monotone,'' one can show that for each initial condition $(t_0,m_0)$, there is a unique optimizer $(m,\alpha)$ for \eqref{def.cU}, and $m$ is also the unique equilibrium for the corresponding MFG. Without convexity, it is still straightforward to produce an optimizer for \eqref{def.cU}, but there can be multiple optimizers, and there can be equilibria for the corresponding MFG which are not optimizers. That is, in general we have
\begin{align*}
    &\emptyset \neq \Big\{ \text{minimizers of MFC problem with data $(\cF,\cG)$} \Big\} \\
    &\qquad \qquad  \subset \Big\{  \text{equilibria of MFG with data $\Big(F = \frac{\delta \cF}{\delta m}, G = \frac{\delta G}{\delta m}\Big)$}\Big\}, 
\end{align*}
but the sets may not be singletons and the inclusion may be strict. 

\subsection{The $N$-particle control problem and the $N$-player game}

We next recall that the problem \eqref{def.cU} arises as the limit of certain symmetric stochastic control problems, whose value functions $\cV^N : [0,T] \times (\R^d)^N \to \R$ are defined by 
\begin{align} \label{def.vn}
    \cV^N(t_0,\bx_0) = \inf_{\balpha} \E\bigg[ \int_{t_0}^T \bigg( \frac{1}{N} \sum_{i = 1}^N L(X_t^i,\alpha_t^i) + \cF \big(m_{\bX_t}^N\big) \bigg) dt + \mathcal{G}\big(m_{\bX_T}^N\big) \bigg], 
\end{align}
subject to 
\begin{align*}
    dX_t^i = \alpha_t^i dt + \sqrt{2} dW_t^i, \quad t_0 \leq t \leq T, \quad X_{t_0}^i = x_0^i, \quad i = 1,...,N,
\end{align*}
where we write 
$ \bX_t = (X_t^1, \dots, X_t^N)$,
and the infimum is taken over $(\R^d)^N$-valued, square integrable processes $\balpha = (\alpha^1,...,\alpha^N)$ adapted to the filtration generated by the independent Brownian motions $W^1,...,W^N$. Here and throughout the article we use the notation $m_{\bx}^N = \frac{1}{N} \sum_{i = 1}^N \delta_{x^i}$ for $\bx \in (\R^d)^N$. 

Under appropriate technical conditions, $\cV^N$ is the unique classical solution of the HJB equation 
\begin{align} \label{hjb.n}
    \begin{cases}
     \ds    - \partial_t \cV^N - \sum_{i = 1}^N \Delta_{x^i} \cV^N + \frac{1}{N} \sum_{i = 1}^N H\big(x^i, ND_{x^i} \cV^N\big) = \cF\big(m_{\bx}^N\big), \quad (t,\bx) \in (0,T) \times (\R^d)^N, 
      \vspace{.1cm}  \\
      \ds   \cV^N(T,\bx) = \cG\big(m_{\bx}^N\big), \quad \bx \in (\R^d)^N, 
    \end{cases}
\end{align}
where the unique optimizer is given in feedback form by 
\begin{align*}
    \alpha_t^i = - D_pH \big(X_t^i, N D_{x^i} \cV^N(t,\bX_t) \big), 
\end{align*}
so that the optimal trajectories for the $N$-particle control problem (from any initial condition) are described by the dynamics 
\begin{align} \label{nopt.dynamics}
    dX_t^i = - D_p H\big( X_t^i, N D_{x^i} \cV^N(t,\bX_t) \big) dt + \sqrt{2} dW_t^i, \quad i = 1,...,N.
\end{align}

We next recall that the potential MFG described above arises as the limit of a sequence of $N$-player stochastic differential games. The $N$-player game of interest is set on a probability space hosting independent $d$-dimensional Brownian motions $(W^{i})_{ i \in \N}$ and i.i.d. random vectors $(\xi^i)_{i \in N}$ with common law $m_0$. 

Player $i$ (for $i \in \{1,...,N\}$) chooses a process $\alpha^i$ from the set $\cA_{t_0}^N$ of square-integrable, $\R^d$-valued processes progressively measurable with respect to the filtration generated by $W^1,...,W^N$ and $\xi^1,...,\xi^N$. The control $\alpha^i$ determines the evolution of their private state process $X^i$ via 
\begin{align*}
    dX_t^i = \alpha_t^i dt + \sqrt{2} dW_t^i, \quad t_0 \leq t \leq T, \quad X_{t_0}^i = \xi^i.
\end{align*}
The goal of player $i$ is to minimize the cost functional
\begin{align*}
    J^{N,i}_{t_0,m_0}\big( \balpha \big) = \E\bigg[ \int_{t_0}^T \bigg(L(X_t^i,\alpha_t^i) + F\big(X_t^i, m_{\bX_t}^{N,-i}\big) \bigg) dt + G\big(X_T^i,m_{\bX_T}^{N,-i}\big) \bigg],
\end{align*}
where we use the notation $m_{\bx}^{N,-i} = \frac{1}{N-1} \sum_{j \neq i} \delta_{x^j}$.
An $N$-player Nash equilibrium (started from initial time $t_0$ and initial distribution $m_0$) is a tuple $\balpha = (\alpha^1,...,\alpha^N)$ such that, for each $i = 1,...,N$, we have 
\begin{align*}
    J^{N,i}_{t_0,m_0}(\balpha) \leq J^{N,i}_{t_0,m_0}\big( (\balpha^{-i},\beta) \big), \quad \forall \,\, \beta \in  \cA^N_{t_0}, \text{ where } (\balpha^{-i},\beta) = \big(\alpha^1,...,\alpha^{i-1},\beta, \alpha^{i+1},...,\alpha^N\big).
\end{align*}
We recall that under appropriate technical conditions, the Pontryagin maximum principle implies that any $N$-player Nash equilibrium must satisfy
\begin{align*}
    \alpha_t^i = - D_pH\big(X_t^i,Y_t^i\big), 
\end{align*}
where $\big(\bX, \bY, \bZ\big) = \big( (X^i)_{i = 1,...,N}, (Y^i)_{i = 1,...,N}, (Z^{i,j})_{i,j = 1,...,N} \big)$ is some solution of the forward-backward stochastic differential equation 
\begin{align} \label{pont.fbsde}
    \begin{cases}
     \ds    dX_t^i = - D_pH \big(X_t^i, Y_t^i\big) dt + \sqrt{2} dW_t^i, \quad t_0 \leq t \leq T,
        \\
     \ds    dY_t^i = \Big( D_x H(X_t^i,Y_t^i) - D_x F\big(X_t^i,m_{\bX_t}^{N,-i}\big) \Big) dt + \sum_{j = 1}^N Z_t^{i,j} dW_t^{j}, \quad t_0 \leq t \leq T, 
     \\
     X_{t_0}^i = \xi^i, \quad Y_T^i = D_x G\big(X_T^i,m_{\bX_T}^{N,-i}\big), 
    \end{cases}
\end{align}
see e.g. \cite[Theorem 2.15]{CarmonaDelarue_book_I}. Moreover, if $D_pH$, $D_x H$, $D_x F$, and $D_x G$ are globally Lipschitz functions, then the Markovian FBSDE \eqref{pont.fbsde} has a unique solution, which satisfies
\begin{align*}
    Y_t^i = u^{N,i}\big(t,\bX_t\big), \quad Z_t^{i,j} = D_{x^j} u^{N,i}\big(t,\bX_t\big), 
\end{align*}
where $\bu^N = (u^{N,1},...,u^{N,N}) : [0,T] \times (\R^d)^N \to (\R^d)^N$ is the unique classical solution to the PDE system
\begin{align} \label{eq.uni}
    \begin{cases}
        \ds - \partial_t u^{N,i} - \sum_{j = 1}^N \Delta_{x^j} u^{N,i} + D_x H\big(x^i, u^{N,i}\big) + \sum_{j = 1}^N D_{x^j} u^{N,i} D_p H\big( x^j, u^{N,j} \big) 
       \vspace{.1cm}  \\
        \ds \hspace{4cm} = D_x F \big(x^i, m_{\bx}^{N,-i}\big) = D_m \cF\big( m_{\bx}^{N,-i}, x^i \big), \quad (t,\bx) \in (0,T) \times (\R^d)^N, 
       \vspace{.2cm} \\
        \ds u^{N,i}(T,\bx) = D_x G\big(x^i,m_{\bx}^{N,-i} \big) = D_m \cG\big(m_{\bx}^{N,-i},x^i\big), \quad \bx \in (\R^d)^N. 
    \end{cases}
\end{align}
This is a consequence of the well-posedness of \eqref{eq.uni} together with the "four-step scheme" of Ma, Protter and Yong \cite{ma1994}, see e.g. \cite{delarue} for a result which applies in this setting. In particular, if any N-player Nash equilibrium exists, it is described by the dynamics
\begin{align} \label{nplayer.equilibrium.dynamics}
    dX_t^i = - D_p H\big(X_t^i,  u^{N,i}(t,\bX_t) \big)dt + \sqrt{2} dW_t^i, \quad t_0 \leq t \leq T, \quad X_{t_0}^i = \xi^i, 
\end{align}
with $u^{N,i}$ solving \eqref{eq.uni}.

\begin{rmk}
    We note that the notion of equilibrium discussed here is typically called an ``open-loop" Nash equilibrium. We refer to the discussion of \cite[Section 2.1.2]{CarmonaDelarue_book_I} for the difference between open-loop and closed-loop equilibria in $N$-player stochastic differential games. Although it would be of interest to extend the results of this paper to the closed-loop setting, this seems to require different ideas.
\end{rmk}

\begin{rmk}\label{rmk:existence?}
    Let us remark that we do not address the question of the existence of open-loop Nash equilibria for the $N$-player game. What we prove is the convergence of the action profile given by \eqref{eq.uni}-\eqref{nplayer.equilibrium.dynamics} which is well-defined, as discussed above. If any equilibrium exists, it necessarily satisfies \eqref{eq.uni}-\eqref{nplayer.equilibrium.dynamics} and, in particular, this means that there is at most one equilibrium. Verifying that the candidate given by \eqref{eq.uni}-\eqref{nplayer.equilibrium.dynamics} in fact provides a Nash equilibrium is unfortunately not straightforward without additional structural assumptions, e.g. convexity of $(x,a) \mapsto L(x,a)$ and of $x \mapsto G(x,m)$ for fixed $m$. We emphasize that this shortcoming is consistent with the rest of the literature on the convergence of open-loop Nash equilibria, which typically assumes the existence of open-loop Nash equilibria for the $N$-player game.
\end{rmk}

\subsection{The region of strong regularity}

A recent result of Cardaliaguet and Souganidis \cite{cardsougvalue} shows that there is an open and dense set 
\begin{align*}
    \cO \subset [0,T) \times \cP_2(\R^d),
\end{align*}
termed the "region of strong regularity" such that, for any $(t_0,m_0) \in \cO$, there is a unique optimizer for the MFC problem, and moreover this optimizer is "stable". 
The stability of the optimizer $(m,\alpha)$ is defined in terms of the \textit{linearization} of \eqref{mfg}, which is the linear forward-backward system
\begin{align} \label{mfg.lin}
    \begin{cases}
      \ds   - \partial_t z - \Delta z + D_p H(x,Du) \cdot Dz  = \Big\langle  \frac{\delta F}{\delta m}(x,m_t,\cdot), \mu_t \Big\rangle \quad (t,x) \in (t_0,T) \times \R^d, 
      \vspace{.2cm}   \\
       \ds  \partial_t \mu = \Delta \mu + \text{div}\big( D_pH(x,Du) \mu \big) + \text{div}\big( D_{pp}H(x,Du) Dz m \big), \quad (t,x) \in (t_0,T) \times \R^d, 
     \vspace{.2cm}   \\
       \ds  z(T,x) = \Big\langle \frac{\delta G}{\delta m}(x,m_T,\cdot), \mu_T \Big\rangle \quad x \in \R^d, \quad \mu_{t_0} = 0, 
    \end{cases}
\end{align}
where $(m,u)$ is as in \eqref{mfg}.
More precisely, we have the following: 
\begin{defn} \label{def.O}
    Given an initial condition $(t_0,m_0) \in [0,T) \times \cP_2(\R^d)$ and an optimizer $(m,\alpha)$ for the MFC problem started from $(t_0,m_0)$, we say that $(m,\alpha)$ is a \textbf{stable optimizer} if $(z,\mu) = (0,0)$ is the only (distributional) solution to the linearized system \eqref{mfg.lin} in the space 
    \begin{align*}
        C^{(1+\gamma)/2, 1 + \gamma} \times C\big([t_0,T] ; (C^{2 + \gamma})^* \big), 
    \end{align*}
    where $u$ is the multiplier associated to $(m,\alpha)$. We define the \textbf{region of strong regularity} to be the set of all initial conditions $(t_0,m_0) \in [0,T) \times \cP_2(\R^d)$ such that
    \begin{enumerate}
        \item there is exactly one optimizer $(m,\alpha)$ for the problem started from $(t_0,m_0)$, and 
        \item this optimizer is stable.
    \end{enumerate}
\end{defn}
The main result of \cite{cardsougvalue} shows that $\cO$ is open and dense in $[0,T] \times \cP_2(\R^d)$, and that the value function $\cU$ satisfies the infinite-dimensional HJB equation 
\begin{align} \label{hjb.inf}
        - \partial_t \cU - \int_{\R^d} \Delta_x \frac{\delta \cU}{\delta m}\big(t,m,x\big) m(dx) + \int_{\R^d} H\Big( x, D_x \frac{\delta \cU}{\delta m}(t,m,x) \Big) m(dx) = \cF(m)
\end{align}
in a classical sense in $\cO$. Meanwhile, \cite{cjms2023} uses this fact to derive sharp convergence results locally uniformly on the set $\cO$.

\subsection{The conjectured selection principle} It is natural to wonder whether there can exist multiple equilibria for the potential MFG initialized within $\cO$ - the answer is yes, and we provide an example in  Section \ref{sec:Example}. Thus, for $(t_0,m_0) \in \cO$, there is a unique optimizer for the MFC problem, but there can still in general be multiple equilibria for the MFG. It is thus natural to ask - does the minimizer of the MFC problem play a special role for the MFG?

Since MFC and MFG are justified by their connection to large but finite-dimensional models, the following is a very appealing conjecture.

\begin{conj} \label{conj.main}
    Assume that $(t_0,m_0) \in \cO$, and let $(m,\alpha)$ denote the unique optimizer for \eqref{def.cU}. For each $N \in \N$, let $\balpha^N$ be a Nash equilibrium for the $N$-player game, and let $\bX^N$ be the corresponding state process. Then, for $t_0 \leq t \leq T$, we have 
    \begin{align*}
     m_t^N \coloneqq   m_{\bX_t^N}^N \xrightarrow{N \to \infty} m_t.
    \end{align*}
    That is, the unique minimizer of the MFC problem is selected by the equlibria of the $N$-player games. 
\end{conj}

The precise form of this conjecture (making use of the region of strong regularity $\cO$) may be new, but the idea that the minimizers of the potential should be selected by the $N$-player game is not. As discussed above, the conjecture has already been verified in \cite{cecchin_daipra_fischer_pelino} for a $2$-state potential game, and in \cite{DelarueTchuendom}, \cite{CecchinDianetti} for certain linear-quadratic models.

\subsection{Submodular potential MFG and the main result}

At present, we do not know how to prove Conjecture \ref{conj.main} in general. However, we will prove that Conjecture \ref{conj.main} holds in the special case of \textit{submodular} potential MFG. A general framework for submodular MFGs has been proposed and studied in \cite{DianettiFerrariFischerNendel, DianettieUnifying, Dianetti25}. We refer in particular to the introduction of \cite{DianettiFerrariFischerNendel} for some discussion of submodularity, including some concrete examples of submodular MFGs which have appeared in the literature. Prior work on submodular MFGs has focused on the analysis of the limiting problem, rather than convergence. The main interesting feature of submodular MFGs is that their (generally non-unique) equilibria have a natural lattice structure. This suggests an alternative selection principle: choose the maximal or minimal element. This idea also appears in \cite{MouZhangminimal} in the context of the master equation. 

Interestingly, the lattice structure plays no direct role in our arguments. We instead exploit a connection between submodularity and the component-wise comparison results of \cite{LionsSeeger}. Moreover, the example presented in Section \ref{sec:Example} shows that the $N$-players games do not consistently select the maximal or minimal element of a submodular game. 

While we can formulate a version of the submodular condition in general dimension (see Section \ref{sec:multid} below), we focus here on the case $d = 1$ for ease of presentation. First, given $m,m' \in \cP(\R)$, we say that $m'$ stochastically dominates $m$, written $m' \geq^{\text{st}} m$, if 
\begin{align*}
   m'\big((-\infty,a]\big) \leq  m\big((-\infty,a]\big), \quad \forall \, a \in \R. 
\end{align*}
We then define submodularity as follows.
\begin{defn} \label{defn.submodular}
    A function $\Phi : \R \times \cP_2(\R) \to \R$ is submodular if for each $x,x' \in \R$ and $m,m' \in \cP_2(\R)$ such that $x' \geq x$ and $m' \geq^{\text{st}} m$, we have
    \begin{align*}
        \Phi(x', m') - \Phi(x, m') \leq \Phi(x',m) - \Phi(x,m).
    \end{align*}
    We say that the MFG described above is submodular if the functions $F$ and $G$ are both submodular. 
\end{defn}
We refer to Section 2.3 of \cite{DianettiFerrariFischerNendel} for some simple examples of submodular functions, and for a discussion of the relationship between submodularity and Lasry-Lions monotonicity.

We are now ready to state precisely the assumptions and main result of the paper. In order to invovke the main results from \cite{cjms2023}, we will make the following regularity assumption:

\begin{assumption} \label{assump.regularity}
    We have $L \in C^3(\R \times \R)$, and there is a constant $C > 0$ such that for all $(x,a) \in \R \times \R$, 
\begin{equation} \label{L.quadgrowth}
    -C + \frac{1}{C} |a|^2 \leq L(x,a) \leq C \big(1 + |a|^2 \big),
\end{equation}
as well as
\begin{equation} \label{L.dx}
   \partial_{aa} L(x,a) \geq \frac{1}{C}, \quad |\partial_xL(x,a)| \leq C(1 + |a|).
\end{equation}
Furthermore, the derivatives of $L$ of order $1$, $2$ and $3$ are bounded on sets of the form $\R \times [-R,R]$, for $R > 0$.

Meanwhile, $\cF \in \cC^3\big(\cP_2(\R)\big)$ and $\cG \in \cC^4\big(\cP_2(\R) \big)$ are bounded, with bounded derivatives up to order $3$ and $4$, respectively. Finally, for $i = 1,2,3$ and for some $0 < \gamma < 1$, we have
\begin{align}
    \sup\limits_{m\in \mathcal{P}_2(\R)} \norm{\frac{\delta^{(i)} \cF}{\delta m^{(i)}}(m, \cdot)}_{C^{2+\gamma}(\R^i;\R)}+\sup\limits_{m\in \mathcal{P}_2(\R)} \norm{\frac{\delta^{(i)} \cG}{\delta m^{(i)}}(m, \cdot)}_{C^{2 +\gamma}(\R^i;\R)}<\infty .
\end{align}
\end{assumption}
Here and throughout the paper $\cC^k\big(\cP_2(\R)\big)$ denotes the set of functions $\Phi : \cP_2(\R) \to \R$ such that for any $i \in \{1,...,k\}$ and multi-index $\alpha$ of length $i$ such that $|\alpha| + i \leq k$, the derivative $D^{\alpha} D_m^i \Phi : \cP_2(\R) \times \R^i \to \R$ exists and is continuous, where $D_m = D_x \frac{\delta}{\delta m}$ is the ``Lions" or intrinsic derivative. We refer to the textbook \cite{CarmonaDelarue_book_I} for more details on this notion of derivative.

In addition to the largely technical Assumption \ref{assump.regularity}, we have our key structural condition.

\begin{assumption} \label{assump.submodular}
   The functions $F(x,m) = \frac{\delta \cF}{\delta m}(m,x)$ and $G(x,m) = \frac{\delta \cG}{\delta m}(m,x)$ are submodular. Equivalently (by Lemma \ref{lem.equiv} below), we have 
   \begin{align*}
       D_{mm} \cF(m,x,x') \leq 0, \quad D_{mm} \cG(m,x,x') \leq 0, \text{ for all } m \in  \cP_2(\R), \quad x,x' \in \R. 
   \end{align*}
\end{assumption}

Here is our main result, which confirms, with a quantitative estimate, the conjectured selection principle in the submodular potential setting.

\begin{thm} \label{thm.main}
   Let Assumptions \ref{assump.regularity} and \ref{assump.submodular} be in force. Fix $p > 4$, and let $\mcl C \subset \mcl O$ be a closed subset of $\mcl [0,T] \times P_2(\R)$ that is bounded in $\mcl P_p(\R)$. Then there exists a constant $C = C(\mcl C) > 0$ such that the following holds: fix $(t_0,m_0) \in \mcl C$, and let $\bX^N = (X_t^{N,1},...,X_t^{N,N})$ be the solution to \eqref{nplayer.equilibrium.dynamics} with $\bu^N$ being the unique classical solution to \eqref{eq.uni}, and $(\xi^1,...,\xi^N) \sim m_0^{\otimes N}$. Let $(m,\alpha)$ be the unique minimizer for the MFC problem started from $(t_0,m_0)$. Then
    \begin{align*}
        \E\Big[ \sup_{t_0 \leq t \leq T} \bd_2^2 \big(m_{\bX_t}^N, m_t \big) \Big] \leq  CN^{-1/2}.
    \end{align*}
\end{thm}

As discussed in Remark \ref{rmk:existence?}, the dynamics \eqref{nplayer.equilibrium.dynamics} are well-defined, and if any $N$-player Nash equilibrium exists, it is unique and its state process coincides with \eqref{nplayer.equilibrium.dynamics}. Thus Theorem \ref{thm.main} resolves Conjecture \ref{conj.main} as  soon as an $N$-player open-loop Nash equilibrium is known to exist; a standard assumption in mean field game limit theory.

The proof of Theorem \ref{thm.main} can be summarized as follows. 
\begin{enumerate}
    \item The results of \cite{cjms2023} show that if $(t_0,m_0) \in \cO$, then the optimal trajectories for the $N$-particle optimization problem \eqref{def.vn} (started from i.i.d. initial conditions) converge to the mean field equilibrium $m = (m_t)_{t_0 \leq t \leq T}$. In light of the dynamics \eqref{nopt.dynamics} and \eqref{nplayer.equilibrium.dynamics} describing the $N$-particle optimizer and the $N$-player equilibrium, respectively, we see that it suffices to compare $u^{N,i}$ with $N D_{x^i} \cV^N$, where $(u^{N,i})_{i = 1,...,N}$ solves \eqref{eq.uni} and $\cV^N$ solves \eqref{hjb.n}. 
    \item The main observation which drives the proof is a connection between the notion of submodularity and the coordinate-wise comparison results of \cite{LionsSeeger}. In particular, we use the methodology of \cite{LionsSeeger} to show that the submodularity of $F$ and $G$ implies that the system \eqref{eq.uni} satisfies certain stability estimates. The stability estimates ultimately lead in Proposition \ref{prop.mainest} to the key bound 
    \begin{align} \label{keyest}
          ND_{x^i} \mcl V^N\left(t, \bx + \frac{C_1}{N}\mbf 1 \right) - \frac{C_2}{N}
            \le  u^{N,i}(t,\bx)
            \le ND_{x^i} \mcl V^N\left(t, \bx - \frac{C_1}{N}\mbf 1 \right) + \frac{C_2}{N}
    \end{align}
    for some $C_1,C_2 > 0$ independent of $N$, where $\mbf 1 = (1,...,1) \in \R^N$. The leveraging of this link between submodularity and component-wise comparison to address the convergence problem for mean field games seems to be new, and is one of the main contributions of the paper.
    
    \item The estimate \eqref{keyest} is not enough to conclude because in this setting we do not expect to have global Lipschitz estimates for $D_{x^i} \cV^N$ which scale appropriately with $N$. In particular, we cannot use \eqref{keyest} to obtain a global estimate on $\big| ND_{x^i} \cV^N(t,\bx) - u^{N,i}(t,\bx)\big|$. Instead, we combine \eqref{keyest} with the results of \cite{cjms2023}, which state that we have good estimates on $D_{x^i} \cV$ \textit{locally} within (the projection of) $\cO$. This leads to a local estimate on $\big|ND_{x^i} \cV^N(t,\bx) - u^{N,i}(t,\bx)\big|$ which, together with the convergence of the dynamics \eqref{nopt.dynamics}, is enough to conclude. 
\end{enumerate}

\section{Preliminaries}

\subsection{Characterization of submodularity}

While we define submodularity in terms of the decreasing differences condition above, we note that for smooth potential functions, it has the following simple interpretation. 

\begin{lem} \label{lem.equiv}
    If $\Phi(x,m) = \frac{\delta \Psi}{\delta m}(m,x)$ for some $\cC^2$ function $\Psi : \cP_2(\R) \to \R$, then $\Phi$ is submodular if and only if 
    \begin{align*}
        D_{mm} \Psi(m,x,y) \leq 0, \quad \forall \, m \in \cP_2(\R), \, x,y \in \R. 
    \end{align*}
\end{lem}

\begin{proof}
    First, suppose that $\Phi$ is submodular. Then, by definition, we have 
    \begin{align*}
        \frac{\delta \Psi}{\delta m}(m',x') - \frac{\delta \Psi}{\delta m}(m',x) \leq  \frac{\delta \Psi}{\delta m}(m,x') - \frac{\delta \Psi}{\delta m}(m,x)
    \end{align*}
    for all $m' \geq^{\st} m$ and $x' \geq x$. Taking $x' = x + h$, dividing by $h$ and sending $h \to 0$, we obtain 
    \begin{align} \label{reduction1}
     m' \geq^{\st} m \implies   D_m \Psi(m',x) \leq D_m \Psi(m,x)
    \end{align}
    for all $x \in \R$. Now fix a smooth, non-negative, and compactly supported map $f : \R \to [0,\infty)$. Then, for any $h > 0$, and $m \in \cP_2(\R)$, set $m_h = \big(\text{Id} + h f \big)_{\#} m$. It is clear that $m_h \geq^{\st} m$, and so we deduce from \eqref{reduction1} that for each $x \in \R$, $m \in \cP_2(\R)$, and smooth, non-negative, and compactly supported $f$, we have
    \begin{align*}
        \int_{\R} f(y) D_{mm} \Psi(m,x,y) m(dy) = \lim_{h \to 0} \frac{1}{h} \Big[ D_m \Psi\big(m_h,x\big) - D_m \Psi\big(m,x\big)  \Big] \leq 0. 
    \end{align*}
    As this is true for any smooth, non-negative $f$, we deduce that $D_{mm} \Psi(m,x,y) \leq 0$ for all $m \in \cP_2(\R)$, $x,y \in \R$. 

    On the other hand, suppose that $D_{mm} \Psi \leq 0$ point-wise. Fix $\mu,\mu' \in \cP_2(\R)$ such that $\mu' \geq^{\st} \mu$. Then we can find a pair of random variables on some probability space such that $\cL(X) = \mu$, $\cL(X') = \mu'$, and $X \leq X'$, a.s. Then, for any fixed $x \in \R$, 
\begin{align*}
    D_m \Psi(\mu',x) - D_m \Psi(\mu,x) = \int_0^1 \E\Big[ D_{mm} \Psi\Big(\mu_t,x, X_t\Big) (X' - X) \Big] dt \leq 0,
\end{align*}
where 
\begin{align*}
    X_t = (1-t) X + t X', \quad \mu_t =\cL(X_t). 
\end{align*}
In other words, we have $D_{m} \Psi(\mu',x) \leq D_m \Psi(\mu,x) $ for any $x \in \R$ and $\mu,\mu' \in \cP_2(\R)$ such that $\mu' \geq^{\st} \mu$. From here, we fix $\mu' \geq^{\st} \mu$, as well as $x' \geq x$, and compute 
\begin{align*}
    \frac{\delta \Psi}{\delta m}(\mu',x') - \frac{\delta \Psi}{\delta m}(\mu',x) &= \int_0^1 D_m \Psi\big(\mu',(1-t) x + tx' \big) (x'-x) dt 
    \\
    &\geq \int_0^1 D_m \Psi\big(\mu,(1-t) x + tx' \big) (x'-x) dt = \frac{\delta \Psi}{\delta m}(\mu,x') - \frac{\delta \Psi}{\delta m}(\mu,x), 
\end{align*}
which completes the proof.
\end{proof}

\subsection{A multi-component maximum principle}
The results in Section \ref{sec:stability} are all based on the following multi-component maximum principle, which is a special case of \cite[Lemma 2.6]{LionsSeeger}.

\begin{lem}\label{lem:max}
	Let $n,m$ be positive integers, and for $i,j,k = 1,...,n$, $l = 1,...,m$, let 
        \begin{align*}
           b^i_l, \, c^i, \, d^i, \, \lambda^i_j,\, \mu^i_{j,k} : [0,T] \times \R^m \to \R
        \end{align*}
    be continuous and bounded. Suppose moreover that they satisfy the sign constraints 
    \begin{align*}
        d^i(t,\bx) \geq 0, \quad \lambda^i_j(t,\bx) \geq 0, \quad \mu^i_{j,k}(t,\bx) \leq 0, \quad \forall \, i,j,k = 1,...,n, \quad (t,x) \in [0,T] \times \R^m.  
    \end{align*}
   Assume that for $i = 1,...,n$, $w^i : [0,T] \times \R^m \to \R$ is a bounded, $C^{1,2}$ function which satisfies the inequality
	\[
		-\del_t w^i - \sum_{l = 1}^m \partial_{ll} w^i + \sum_{l=1}^m b^i_l  \del_{l} w^i + c^i w^i + d^i \le \sum_{j \neq i} \lambda^i_j w^j + \sum_{j,k \neq i} \mu^i_{j,k} w^j w^k \quad \text{in } (0,T) \times \RR^m.
	\]
    Then, we have the implication
	\[
		w^j(T, \cdot) \le 0 \text{ for all }j \quad \Rightarrow \quad w^j(t,\cdot) \le 0 \text{ for all $j$ and $t< T$}.
	\]
\end{lem}

We note that above, we are writing $\bx = (x^1,...,x^m)$ for the general element of $\R^m$, and $\partial_l$, $\partial_{ll}$ denote $\partial_{x^l}$ and $\partial_{x^lx^l}$, respectively.

\section{The stability argument}\label{sec:stability}

In this section, we study solutions $\bm{u} = (u^i)_{i = 1,...,n}$ of the following non-linear system of equations:
\begin{equation}\label{eq:general_system}
    \begin{dcases}
        -\del_t u^i - \sum_{j=1}^n \del_{jj} u^i + \sum_{j=1}^n f^j(x^j,u^j) \del_j u^i + g^i(x,u^i) = 0 \quad \text{in } (0,T) \times \RR^n, \\
        u^i(T,\cdot) = u_T^i \quad \text{in } \R^n.
    \end{dcases}
\end{equation}
We write $\bx = (x^1,...,x^n)$ for the general element of $\R^n$, and, as in the previous section, use $\partial_j$ and $\partial_{jj}$ as short-hand for $\partial_{x^j}$ and $\partial_{x^jx^j}$. The data for this system consists of functions $\bm{f} = (f^i)_{i = 1,...,n}$, $\bg = (g^i)_{i = 1,...,n}$ and $\bu_T = (u_T^i)_{i = 1,...,n}$, where
\begin{align*}
    f^i = f^i(x,y) : \R \times \R \to \R, \quad g^i = g^i(\bx,y) : \R^n \times \R \to \R, \quad u_T^i = u_T^i(\bx) :  \R^n \to \R, \quad i = 1,...,n, 
\end{align*}
and the unknown is a map $\bm{u} = (u^i)_{i = 1,...,n} : [0,T] \times \R^n \to \R^n$. We will make the following assumption on $\bm{f}$ and $\bg$. 

\begin{assumption}\label{assump:fg_coordinates}
    The functions $f^i,g^i$ are bounded and $C^2$, with bounded derivatives up to order $2$. Moreover, we have
    \[
        \del_{y} f^i \ge 0, \quad \forall \,\, i = 1,...,n, \text{  and } \quad \partial_{x^j} g^i \geq 0, \quad \forall \,\, i,j = 1,...,n, \,\, i \neq j. 
    \]
\end{assumption}
Regarding the terminal condition, we assume the following.
\begin{assumption} \label{assump:uTi}
    For each $i$ and some $0 < \alpha < 1$, the terminal condition $u_T^i$ is bounded and $C^{2,\alpha}$, with bounded derivatives up to order $2$, and satisfies
    \begin{align*}
        \partial_j u_T^i \leq 0, \quad \forall \,\, i,j = 1,...,n, \,\, i\neq j. 
    \end{align*}
\end{assumption}
Under solely the boundedness and regularity conditions contained in Assumptions \ref{assump:fg_coordinates} and \ref{assump:uTi}, it is straightforward to check that \eqref{eq:general_system} has a unique bounded classical solution, whose derivatives are bounded up to order $2$. For simplicity of notation, when Assumption \ref{assump:fg_coordinates} is in force, we denote by $C_{\bm{f}}$, $C_{\bm{g}}$ the following quantities: 
\begin{align} \label{def.cfcg}
    C_{\bm{f}} \coloneqq \max_{i = 1,...,n}  \|\partial_x f^i \|_{\infty} \vee \max_{i = 1,...,n} \|\partial_y f^i\|_{\infty}, \quad C_{\bm{g}} = \max_{i = 1,...,n} \| \partial_{x^i} g^i\|_{\infty} \vee \max_{i = 1,...,n} \| \partial_y g^i \|_{\infty}.
\end{align}
When Assumption \ref{assump:uTi} holds, we also use the following notation:
\begin{align}
C_{\bm{u_T}} \coloneqq \max_{i = 1,...,n} \| \partial_i u_T^i\|_{\infty}.
\end{align}

The results in the following subsections are adaptations of those obtained in \cite[Section 5]{LionsSeeger}, and we make use of a multi-component maximum principle (Lemma \ref{lem:max} above) that is drawn from that paper. The proofs here are simpler in view of the regularizing second order term, from which one obtains existence and uniqueness of continuously differentiable solutions.

\subsection{Propagation of coordinate-wise estimates}

Throughout this section, Assumptions \ref{assump:fg_coordinates} and \ref{assump:uTi} are in force, and we assume that $\bm{u} = (u^i)_{i = 1,\ldots,n}$ is a bounded classical solution to \eqref{eq:general_system}. We note for later use that by differentiating \eqref{eq:general_system}, we find that the functions $w^{i,j} \coloneqq \partial_j u^i$ satisfy
\begin{align}
    \label{eq.wij}
          \nonumber   &- \partial_t w^{i,j} - \sum_{k = 1}^n \partial_{kk} w^{i,j} + \sum_{k = 1}^n f^k(x^k,u^k) \partial_{k} w^{i,j} + \sum_{k = 1}^n \partial_y f^k(x^k,u^k) w^{k,j} w^{i,k}
            \\
            &\qquad \qquad +  \partial_x f^j(x^j,u^j) w^{i,j} + \partial_{x^j} g^i(x, u^i) + \partial_y g^i(x,u^i) w^{i,j} = 0. 
\end{align}

\begin{lem}\label{lem:djui}
   Suppose that Assumptions \ref{assump:fg_coordinates} and \ref{assump:uTi} hold. Then, for each $t \in [0,T]$ and $i,j = 1,...,n$, we have the estimate
    \[
        \del_j u^i(t,\cdot) \le \delta_{ij} e^{C(T-t)} \norm{ (\del_i u^i_T)_+}_\infty, \quad C = C\big(T, C_{\bm{f}}, C_{\bm{g}} \big). 
    \]
\end{lem}

\begin{proof}
    For $i \neq j$, we rewrite \eqref{eq.wij} as 
    \begin{align*}
      - \partial_t w^{i,j} - \sum_{k = 1}^n \partial_{kk} w^{i,j} &+ \sum_{k = 1}^n f^k \partial_k w^{i,j} + \Big( \partial_y f^i \partial_i u^i + \partial_y f^j \partial_j u^j +  \partial_x f^j + \partial_y g^i \Big) u^{i,j}
      \\
      & + \partial_{x^j} g^i = - \sum_{k \neq i,j} \partial_y f^k w^{k,j} w^{i,k}. 
    \end{align*}
    The arguments of each derivative of $f$ and $g$ are suppressed for convenience. Applying Lemma \ref{lem:max} to the system satisfied by $(w^{i,j})_{i \ne j}$ yields $w^{i,j} \le 0$ for all $i \ne j$, as desired.

    We next use the non-positivity of $w^{i,j}$ and Assumption \ref{assump:fg_coordinates} to deduce that $w^{i,i}$ satisfies 
    \begin{align*}
        - \partial_t w^{i,i} - \sum_{k = 1}^n &\partial_{kk} w^{i,i} + \sum_{k = 1}^n f^k \partial_k w^{i,i} + \big(\partial_x f^i + \partial_y g^i\big) w^{i,i} 
        \\
        &= - \partial_{x^i} g^i - \sum_{ k \neq i} \partial_y f^k w^{k,i} w^{i,k} - \del_y f^i (w^{i,i})^2 \leq \| \partial_{x^i} g^i \|_{\infty}.
    \end{align*}
    The bound on $\del_i u^i$ now follows from the standard maximum principle applied to each $w^{i,i}$.
\end{proof}

\begin{rmk}
    Only the nonnegativity of $\del_y f^i$ is used in the last step above; however, observe that if this derivative is strictly positive, then in fact $\del_i u^i$ is bounded uniformly in time for all $i$, similarly in spirit to the one-sided derivative estimates for scalar conservation laws due to Lax \cite{Lax_book}. We do not use this observation in the present paper, in which we work on a finite time horizon.
\end{rmk}

\subsection{Comparison and stability} Lemma \ref{lem:djui} allows us to restrict to solutions of \eqref{eq:general_system} under the following condition:
\begin{equation}\label{u_off_diagonal}
    \bphi = (\phi^i)_{i = 1,...,n}: [0,T] \times \RR^n \to \RR^n \text{ satisfies } \del_j \phi^i \le 0 \quad \text{in } [0,T] \times \RR^n \text{ for all } i \ne j,
\end{equation}
for which we have the following comparison principle.

\begin{lem}\label{lem:comparison}
    Under Assumption \ref{assump:fg_coordinates}, let $\bu$ and $\bv$ be respectively a bounded classical sub- and super-solution of \eqref{eq:general_system} with uniformly bounded derivatives, and assume that at least one of $\bu$ or $\bv$ satisfies \eqref{u_off_diagonal}.
    If $u^i_T \le v^i_T$ for all $i \in \{1,\ldots, n\}$, then $u^i(t,\cdot) \le v^i(t,\cdot)$ for all $i \in \{1,2,\ldots, n\}$ and $t < T$.
\end{lem}

\begin{proof}
    We first give the proof in the case that $\bv$ satisfies condition \eqref{u_off_diagonal}. We set $w^i = u^i - v^i$ for $1 \le i \le n$. Then the functions $(w^i)_{i=1}^n$ satisfy
    \[
      -\del_t w^i - \sum_{j=1}^n \del_{jj}^2 w^i + \sum_{j=1}^n f^j(x^j,u^j) \del_j w^i + \sum_{j = 1}^n \Big( f^j(x^j,u^j) - f^j(x^j,v^j) \Big) \partial_j v^i + g^i(\bx,u^i) - g^i(\bx,v^i) \leq 0, 
    \]
    which we rewrite as 
    \begin{align*}
        - \partial_t w^i - \sum_{j = 1}^n \partial_{jj}^2 w^i + \sum_{j = 1}^n f^j(x^j,u^j) \partial_j w^i + \big(\alpha^{i,i} + \beta^i\big)  w^i \leq -  \sum_{j \neq i} \alpha^{i,j} w^j,
    \end{align*}
    with 
    \begin{align*}
        \alpha^{i,j} =  \partial_j v^i \int_0^1 \partial_y f^j\big(x^j, \lambda u^j + (1-\lambda) v^j \big) d\lambda \leq 0, \quad \beta^i = \int_0^1 \partial_y g^i\big(\bx, \lambda u^i + (1-\lambda) v^i \big) d\lambda. 
    \end{align*}
    The result now follows from Lemma \ref{lem:max}.

    For the case that $\bu(t,\cdot)$ satisfies \eqref{u_off_diagonal}, we instead write the equation for $w^i = u^i - v^i$ as 
     \[
      -\del_t w^i - \sum_{j=1}^n \del_{jj}^2 w^i + \sum_{j=1}^n f^j(x^j,v^j) \del_j w^i + \sum_{j = 1}^n \Big( f^j(x^j,u^j) - f^j(x^j,v^j) \Big) \partial_j u^i + g^i(\bx,u^i) - g^i(\bx,v^i) = 0,
    \]
    and the rest of the proof is almost identical.
\end{proof}

The above comparison principle leads, by shifting the solutions in both the independent and dependent variables, to the following stability result.

\begin{lem}\label{lem:stability}
    Suppose that $\bu$ solves \eqref{eq:general_system}, while $\wt{\bu}$ solves the same system with data $(\wt{\bm{f}},\wt{\bg}, \wt{\bu}_T)$ in place of $(\bm{f},\bg,\bu_T)$. Assume that both sets of data satisfy Assumptions \ref{assump:fg_coordinates} and \ref{assump:uTi}.
    Then, setting
    \[
        \eps := \max_{i = 1,...,n} \Big\{ \norm{u_T^i - \tilde u_T^i}_\infty \vee \norm{f^i - \tilde f^i}_\infty \vee \norm{g^i - \tilde g^i}_\infty \Big\}
    \]
   there exist constants $C_1, C_2 > 0$ which depend only on $T$, $C_{\bm{f}}$, $C_{\bg}$ and $C_{\bm{u}_T}$ such that
    \[
        u^i\big(t,\bx + C_1\eps \ind\big) - C_2\eps
        \le \tilde u^i(t,\bx)
        \le u^i\big(t, \bx - C_1\eps \ind\big) + C_2\eps, 
    \] 
    for each $(t,\bx) \in [0,T] \times \R^n$ and $i = 1,...,n$.
\end{lem}
We note that in Lemma \ref{lem:stability}, we use the notation $\ind = (1,...,1) \in \R^n$. 

\begin{proof}[Proof of Lemma \ref{lem:stability}]
    Lemma \ref{lem:djui} implies that the coordinate-wise condition \eqref{u_off_diagonal} is satisfied by both $\bu$ and $\tilde \bu$ for all $t < T$.
    
    Now fix smooth nonnegative functions $\phi,\psi: [0,T] \to \RR$ satisfying
    \[
        \phi(T) = 0 \quad \text{and} \quad \psi(T) = \eps,
    \]
    and set, for $i = 1,2,\ldots, n$,
    \[
        u^{i,+}(t,\bx) = u^i\big(t, \bx - \phi(t)\ind \big) + \psi(t).
    \]
  
    Then $\tilde u^i_T \le u^{+,i}_T$, and, by explicit computation, we have
    \begin{align}
        -\del_t u^{i,+} &- \sum_{j=1}^n \del_{jj}^2 u^{i,+} + \tilde f^j( x^j, u^{j,+} ) \del_j u^{i,+} + \tilde g^i(\bx, u^{i,+}) \nonumber \\
        &= \sum_{j=1}^n \left[ \tilde f^j(x^j, u^{j,+}) - f^j(x^j -  \phi,  u^{j,+} - \psi) +  \phi'(t) \right]\del_j u^{i,+} \notag \\
        &\qquad + \tilde g^i(\bx,u^{i,+}) - g^i\big(\bx - \phi \ind , u^{i,+} - \psi\big) - \psi'(t).
        \label{RHS_nonnegative}
    \end{align}
    We now use Assumption \ref{assump:fg_coordinates} (in particular the fact that $\partial_y f^i \geq 0$) to estimate, for all $j \in \{1,2,\ldots, n\}$,
    \begin{align}
        \tilde f^j(x^j, u^{j,+}) - f^j\big(x^j -  \phi ,  u^{j,+} - \psi \big) + \phi'(t)
        &\ge \phi'(t) - \norm{f^j - \tilde f^j}_\infty - \norm{ \partial_x f^j }_{\infty} \phi(t) \notag \\ 
        &\ge \phi'(t) - \eps - C_{\bm{f}} \phi,\label{phieffect_lower}
    \end{align}
    and, similarly,
    \begin{align}
        \tilde f^j(x^j, u^{j,+}) - f^j\big(x^j - \phi,  u^{i,+} - \psi \big) +  \phi'(t)
        &\le \phi'(t) + \norm{\tilde f^j - f^j}_\infty + \norm{\partial_x f^j}_\infty \phi(t) + \norm{\partial_y f^j}_\infty \psi(t) \notag\\
        &\le  \phi'(t) + \eps + C_{\bm{f}} (\phi + \psi). \label{phieffect_upper}
    \end{align}
   Next, we use Assumption \ref{assump:fg_coordinates} again (in particular, the fact that $\partial_{x^j} g^i \geq 0$ for $i \neq j$) to estimate
    \begin{align}
    \nonumber    \tilde g^i(\bx,u^{i,+}) - &g^i\big(\bx - \phi \ind , u^{i,+} - \psi \big) - \psi'(t)\\
        &\ge -\psi'(t) - \norm{(g^i - \tilde g^i)_+}_\infty - \norm{ (\partial_{x^i} g^i)_-}_\infty \phi - \norm{\partial_y g^i}_\infty \psi \notag\\
        &\ge- \psi'(t) - \eps - C_{\bg} ( \phi + \psi)
        . \label{psieffect}
    \end{align}
    We now impose that $\phi$ satisfies
    \begin{equation}\label{phi_equation}
        -\phi' = \eps + C_{\bm{f}}(\phi + \psi),
    \end{equation}
    which implies that the right-hand side, and therefore also the left-hand side, of \eqref{phieffect_upper} is nonpositive for all $j = 1,2,\ldots, n$. We now take advantage of the fact that, by Lemma \ref{lem:djui}, we have $\del_j u^{i,+} \le 0$ for $i \ne j$, and, for some $\tilde C  = \tilde C(C_{\bm{f}}, C_{\bm{g}}, C_{\bm{u}_T}) > 0$, $\del_i u^{i,+} \le \tilde C$. We can thus use \eqref{phieffect_lower} (together with the signs on $\partial_j u^{i,+}$ and the left-hand side of \eqref{phieffect_upper}) to obtain
    \begin{align*}
        \sum_{j=1}^n &\left[ \tilde f^j(x^j, u^{j,+}) - f^j\big(x^j -  \phi,  u^{j,+} - \psi \big) + \phi'(t) \right]\del_j u^{i,+}\\
        &\ge \left[ \tilde f^i(x^i, u^{i,+}) - f^i\big(x^i -  \phi,  u^{i,+} - \psi \big) + \phi'(t) \right] \del_i u^{i,+}\\
        &\ge \left[ \tilde f^i(x, u^{i,+}) - f^i(x -  \phi,  u^{i,+} - \psi) + \phi'(t) \right] \left( \del_i u^{i,+}\right)_+\\
        &\ge  \tilde C\left[ \phi'(t) - \eps - C_{\bm{f}} \phi \right]
        \ge - \tilde C \Big( 2 \eps + C_{\bm{f}} \big[2\phi + \psi\big] \Big).
    \end{align*}
    We thus conclude, in view of the lower bound \eqref{psieffect}, that the right-hand side of \eqref{RHS_nonnegative} is nonnegative, and $u^{+}$ is therefore a super-solution of the equation satisfied by $\tilde u$, if we impose that
    \begin{equation}\label{psi_equation}
        -\psi' = \wt{C} \Big(2\eps + C_{\bm{f}}\big[ 2 \phi + \psi \big] \Big) + \eps + C_{\bm{g}} \big[\phi + \psi \big] = \Big(2 \wt{C} C_{\bm{f}} + C_{\bm{g}} \Big) \phi + \Big(\wt{C} C_{\bm{f}} + C_{\bm{g}} \Big) \psi + \big(2 \wt{C} + 1 \big) \eps. 
    \end{equation}
    Upon setting
    \[
        A = \begin{pmatrix} C_{\bm{f}} & C_{\bm{f}} \\ 2 \wt{C} C_{\bm{f}} + C_{\bm{g}} & \wt{C} C_{\bm{f}} + C_{\bm{g}} \end{pmatrix},
    \]
    the explicit solution of the system \eqref{phi_equation}-\eqref{psi_equation} can be written as
    \[
        \begin{pmatrix}
            \phi(t) \\
            \psi(t)
        \end{pmatrix}
        = 
        \exp\big((T-t) A \big) 
        \begin{pmatrix}
           0 \\
            \eps
        \end{pmatrix}
        + 
        A^{-1} \Big(\exp((T-t)A - \Id \Big)
        \begin{pmatrix}
           \eps \\
             (1 + 2\tilde C) \eps
        \end{pmatrix}.
    \]
    The matrices $\exp((T-t)A)$ and $A^{-1} \big(\exp((T-t) A) - \Id \big)$ have all nonnegative entries. Indeed, since $A$ has all positive entries, so do all of its powers, so 
    \begin{align*}
        \exp\big((T-t) A \big) = \sum_{k = 0}^{\infty} \frac{(T-t)^k}{k!} A^k
    \end{align*}
    also has non-negative entries. The same argument applies to
    \begin{align*}
        A^{-1} \big(\exp((T-t) A) - \Id\big) = A^{-1} \sum_{k = 1}^{\infty} \frac{(T-t)^k}{k!} A^k = \sum_{k = 1}^{\infty} \frac{(T-t)^k}{k!} A^{k-1}.
    \end{align*}
    It therefore follows that, for some $C  = C\big(T,C_{\bm{f}}, C_{\bm{g}}, C_{\bm{u}_T} \big) > 0$,
    \[
        0 \le \phi(t) \wedge \psi(t) \le
        \phi(t) \vee \psi(t)  \le C \eps.
    \]
    The comparison principle (Lemma \ref{lem:comparison}) and the coordinate-wise estimates for $\bu$ implied by Lemma \ref{lem:djui} then imply that
    \begin{align*}
        \tilde u^i(t,\bx) & \le u^{i,+}(t,\bx) = u^i\big(t, \bx - \phi(t)\ind \big) + \psi(t) 
        \le u^i\big( t, \bx - C\eps \ind \big) + C\norm{(\del_i u^i)_+}_\infty \eps + C\eps
        \\
        &\leq u^i\big(t, \bx - C \eps \ind \big) + C(1 + \wt{C}),
    \end{align*}
    and we conclude upon taking $C_1 = C$ and $C_2 = (1+ \tilde C) C$. We note that the assumption that $\big(\wt{\bm{f}}, \wt{\bm{g}}, \wt{\bu}_T\big)$ satisfies Assumptions \ref{assump:fg_coordinates} and \ref{assump:uTi} is used only in the final step, where Lemma \ref{lem:comparison} is invoked. The argument for the lower bound of $\tilde u^i$ is symmetric. 
\end{proof}

\subsection{The stability result for $N$-player games}

We conclude with the main stability result comparing the systems coming from the $N$-player mean field control problem and the $N$-player game.

\begin{prop} \label{prop.mainest}
    Let Assumptions \ref{assump.regularity} and \ref{assump.submodular} hold. Then there exist constants $C_1,C_2 > 0$ such that, if, for $N \ge 1$, $\mcl V^N$ and $(u^{N,i})_{i=1}^N$ are respectively the solutions of the the HJB equation \eqref{hjb.n} and the open-loop $N$-player game PDE system \eqref{eq.uni}, then
    \begin{enumerate}[(a)]
        \item For all $i, j = 1,2,\ldots, N$, $D_{x_ix_j} \mcl V^N \le \frac{C_1}{N} \delta_{ij}$ and $D_{ x^j} u^{N,i} \le C_1 \delta_{ij}$.
        \item For all $i = 1,...,N$, and all $(t,\bx) \in [0,T] \times \R^N$,
        \[
            ND_{x^i} \mcl V^N\left(t, \bx + \frac{C_1}{N}\mbf 1 \right) - \frac{C_2}{N}
            \le  u^{N,i}(t,\bx)
            \le ND_{x^i} \mcl V^N\left(t, \bx - \frac{C_1}{N}\mbf 1 \right) + \frac{C_2}{N}.
        \]
    \end{enumerate}
\end{prop}

The proof will require the following technical result. The proof is identical to that of \cite[Lemma 3.1]{CDJS}, and so is omitted. 

\begin{lem} \label{lem.boundeddrift}
    Under Assumption \ref{assump.regularity}, there is a constant $C$ which is independent of $N$ such that $\|u^{N,i}\|_{\infty} \leq C$ for all $N \in \N$ and $i = 1,...,N$. 
\end{lem}

\begin{proof}[Proof of Proposition \ref{prop.mainest}]
    Differentiating \eqref{hjb.n}, we see that the functions $\wt{u}^{N,i} \coloneqq N D_{x^i} \cV^N$ satisfy
    \begin{align*}
        \begin{cases}
           \ds  - \partial_t \wt{u}^{N,i} - \sum_{j = 1}^N \partial_{jj} \wt{u}^{N,i} + \partial_x H\big(x^i, \wt{u}^{N,i} \big) + \sum_{j = 1}^N \partial_j \wt{u}^{N,i} \partial_p H\big(x^j, \wt{u}^{N,j} \big) 
           \\
           \hspace{5cm} = \partial_x F\big(x^i, m_{\bx}^{N} \big), \quad (t,\bx) \in (0,T) \times \R^N, \vspace{.2cm}
           \\
         \wt{u}^{N,i}(T,\bx) = \partial_x G\big(x^i, m_{\bx}^{N} \big), \quad \bx \in \R^N. 
        \end{cases}
    \end{align*} 
    Thus, $u^{N,i}$ and $\wt{u}^{N,i}$ solve systems of the form \eqref{eq:general_system} with the data $(f,g)$ and $(\tilde f, \tilde g)$, given by
    \begin{align*}
        f^i(x,y) = \tilde f^i(x,y) = \partial_p H(x,y), 
    \end{align*}
    and 
    \begin{align*}
        &g^i(\bx,y) = \partial_xH (x^i,y) - \del_x F\big(x^i, m^N_\bx\big), \qquad 
        \tilde g^i(\bx,y) = \partial_x H(x^i, y) - \partial_x F\big(x^i,m^{N, -i}_\bx\big).
    \end{align*}
    Moreover, we have the terminal conditions
    \begin{align*}
         u^{N,i}(T,\bx) = u_T^i(\bx) \coloneqq  \partial_x G\big(x^i,m^N_\bx\big), \quad  \tilde{u}^{N,i}(T,\bx) = \wt{u}_T^i(\bx) \coloneqq \del_x G\big(x^i,m^{N,-i}_\bx\big).
\end{align*}
The monotonicity conditions in Assumption \ref{assump:fg_coordinates} are satisfied in view of the convexity of $H$ in $p$ and the submodularity of $F$ and $G$. The conditions on $L$ appearing in Assumption \ref{assump.regularity} guarantee that the derivatives of $H$ up to order $3$ are bounded on sets of the form $\R \times [-R,R]$ for $R > 0$. Thus, in light of Lemma \ref{lem.boundeddrift}, we can assume without loss of generality that the derivatives of $H$ up to order $3$ are bounded. Together with the regularity conditions of $\cF$ and $\cG$ from Assumption \ref{assump.regularity}, this allows us to deduce that the data $(\bm{f},\bm{g},\bm{u_T})$ and $(\wt{\bm{f}},\wt{\bm{g}}, \wt{\bu_T})$ both satisfy Assumptions \ref{assump:fg_coordinates} and \ref{assump:uTi}. Moreover, the constants $C_{\bm{f}}$, $C_{\bg}$, $C_{\bm{u}_T}$ are plainly bounded independently of $N$. 

Moreover, under Assumption \ref{assump.regularity}, the maps $m \mapsto \partial_x F(x,m)$ and $m \mapsto \partial_x G(x,m)$ are uniformly Lipschitz with respect to the total variation norm $\|\cdot\|_{\text{TV}}$; indeed, the Lipschitz constant of $\partial_x F$ with respect to the total variation norm is bounded by the $L^{\infty}$ norm of the linear derivative $\frac{\delta}{\delta m}\Big[ \partial_x \cF \Big]$, which is bounded under Assumption \ref{assump.regularity}. It follows that
\begin{align*}
    |\partial_x F(x^i,m_{\bx}^N\big) - \partial_x F\big(x^i,m_{\bx}^{N,-i}) \big| +  |\partial_x 
    G(x^i,m_{\bx}^N\big) - \partial_x G\big(x^i,m_{\bx}^{N,-i}) \big| \leq C \| m_{\bx}^{N} - m_{\bx}^{N,-i} \|_{\text{TV}} \leq C/N, 
\end{align*}
and hence
\begin{align*}
    \max_{i = 1,...,N} \| u^{N,i}(T,\cdot) - \wt{u}^{N,i}(T,\cdot) \|_{\infty} \leq C/N, \qquad  \max_{i = 1,...,N} \| g^i - \wt{g}^i \|_{\infty} \leq C/N.
\end{align*}
The result thus follows from Lemmas \ref{lem:djui} and \ref{lem:stability}.
\end{proof}

\section{Proof of the convergence result}\label{sec:convergence_proof}

\subsection{Set-up and notation}

We begin by introducing notation, essentially borrowed from \cite{cjms2023}. First, given $(t_0,m_0)$, let $(m_t)_{t_0 \leq t \le T}$ denote the (unique, by the definition of $\cO$) optimal trajectory started from $(t_0,m_0)$. We follow the convention of \cite{cjms2023}, extending $m$ to all of $[0,T]$ by setting $m_t = m_0$ for $t < t_0$. For $\eps > 0$, we then set
\[
    \cT_{\eps}(t_0,m_0) = \Big\{ (t,n) \in \big(t_0 - \eps \vee 0,T \big] \times \cP_2(\R) : \bd_2\big(m_t,n\big) < \eps\Big\}.
\]
Throughout this section, we let $q > 2$. Then, for $R > 0$ and $N \in \NN$, we also set
\begin{align*}
    &\cT_{\eps,R}(t_0,m_0) = \cT_{\eps}(t_0,m_0) \bigcap \Big\{ (t,n) \in [0,T] \times \cP_2(\R) : M_q(n) < R^q \Big\}, \quad M_q(m) = \int_{\R} |x|^q m(dx) \quad \text{and}
    \\
    &\cT_{\eps,R}^N(t_0,m_0) = \Big\{(t,\bx) \in [0,T] \times \R^N : (t,m_{\bx}^N) \in \cT_{\eps, R}(t_0,m_0) \Big\}. 
\end{align*}

We now record uniform moment bounds for optimal MFC trajectories, which are reliant on the fact that, in light of Lemma \ref{lem.boundeddrift}, we may assume without loss of generality that
\begin{equation}\label{DpH_bound}
    C_0 := \sup_{(x,p)} |D_p H(x,p)| < \infty.
\end{equation}
The proof involves standard computations and an applications of Gr\"onwall's inequality, and is hence omitted.

\begin{lem}\label{lem:optimal_MFC_moment_bound}
    Let $r \ge 2$. Then there exists a constant $K_{r,T,C_0} > 0$ such that, if $(t_0,m_0) \in \mcl O$ with $m_0 \in \mcl P_r(\R)$, then
    \[
        \sup_{t \in [0,T]} \mcl M_r(m_t) \le K_{r,T,C_0}\big( \mcl M_r(m_0) + 1 \big).
    \]
\end{lem}

We work on a fixed filtered probability space $(\Omega, \mcl F, (\mcl F_t)_{t \in [0,T]}, \mbb P)$ hosting independent Brownian motions $(W^i)_{i \in \N}$, as well as i.i.d. random variables $(\xi^i)_{i \in \N}$ with $\xi^i \sim m_0$, which are independent of $(W^i)_{i \in \N}$. We denote by $\bX^N = \big(X^{N,1},\ldots,X^{N,N}\big)$ the (open-loop) Nash equilibria started from initial time $t_0$ and initial conditions $(\xi^i)_{i = 1,\ldots,N}$, which we recall is described by the dynamics
\begin{align} \label{XN.dynamics}
    dX_t^{N,i} = - D_pH\big(X_t^{N,i},  u^{N,i}(t,\bX_t^N) \big) dt + \sqrt{2} dW_t^i, \quad t_0 \leq t \leq T, \quad X_{t_0}^{N,i} = \xi^i, \quad i = 1,\ldots,N, 
\end{align}
where $(u^{N,i})_{i = 1,\ldots,N}$ satisfies \eqref{eq.uni}. 

\begin{rmk}\label{rem:bX_bounded}
    From the uniform-in-$N$ boundedness of $u^{N,i}$ from Lemma \ref{lem.boundeddrift}, we see that we indeed do not lose generality in assuming \eqref{DpH_bound}. Note that this implies that $\sup_{t_0 \le t \le T} |\bX_t|$ belongs to $L^r(\Omega)$ whenever $m_0 \in \mcl P_r(\R)$.
\end{rmk}

\subsection{The proof}

The following is the main technical lemma which we will need to prove Theorem \ref{thm.main}. It is obtained by combining Proposition \ref{prop.mainest} with  the arguments in \cite{cjms2023}.

\begin{lem} \label{lem.conv1}
    Let $(t_0,m_0) \in \mcl O$ be such that $m_0 \in \mcl P_q(\R)$, and choose $R > \mcl M_q(m_0)^{1/q}$. Then there exists $0 < \eps < 1$ such that $\cT_{\eps}(t_0,m_0) \subset \mcl O$, and there exists a constant $C = C(\eps,R) > 0$ such that, for each $N \in \N$,
    \begin{align*}
        \Big|  u^{N,i}(t,\bx) -  D_m \cU\big(t, m_{\bx}^N,x^i\big) \Big| \leq \frac{C}{N} \quad \text{for all } (t,\bx) \in \cT_{\eps,R}^N(t_0,m_0). 
    \end{align*}
\end{lem}

\begin{proof}
    By \cite[Proposition 6.5]{cjms2023}, there exists a constant $0 < \eps < 1$ such that $\cT_{2\eps}(t_0,m_0) \subset \cO$, and $D_m \cU$ is globally Lipschitz on $\cT_{2\eps}(t_0,m_0)$ with a Lipschitz constant $L > 0$ possibly depending on $\eps$. 

    Meanwhile, given $2 < r < q$, it follows from the compactness of the inclusion $\mcl P_q(\RR^d) \subset \mcl P_r(\RR^d)$, the continuity of the map $[0,T] \ni t \mapsto m_t \in \mcl P_q(\R)$, and the continuity of the $\mbf d_2$-distance in both arguments with respect to $\mbf d_r$ that $\cT_{2\eps,R+1}(t_0,m_0)$ is a precompact subset of $[0,T] \times \cP_{r}(\R)$. Thus, \cite[Theorem 2.6]{cjms2023} implies that there is a constant $\tilde C > 0$ such that 
    \begin{align} \label{convcomp.1}
        \Big| N D_{x^i} \cV^{N}(t,\bx) - D_m \cU\big(t,m_{\bx}^N,x^i\big)\Big| \leq \frac{\tilde C}{N} \quad \text{for all } (t,\bx) \in \cT^N_{2\eps,R+1}(t_0,m_0). 
    \end{align}
    Now let $C_1$ be the constant from Proposition \ref{prop.mainest}, and notice that, for all sufficiently large $N$ depending only on $\eps$ and $R$,
    \begin{align} \label{convcomp.2}
        (t,\bx) \in \cT_{\eps,R}^N(t_0,m_0) \implies \Big(t, \bx \pm \frac{C_1}{N} \ind \Big) \in \cT_{2\eps, R+1}^N(t_0,m_0).
    \end{align}
    Thus, combining \eqref{convcomp.1} and \eqref{convcomp.2} with Proposition \ref{prop.mainest} and the Lipschitz continuity of $D_m \cU$ on $\cT_{2\eps}(t_0,m_0)$, we see that, for $N$ large enough and all $(t,\bx) \in \cT_{\eps,R}^N(t_0,m_0)$, we have 
    \begin{align*}
        u^{N,i}(t,\bx) -  D_m \cU\big(t, m_{\bx}^N,x^i\big) 
            &= u^{N,i}(t,\bx) -  N D_{x^{i}} \cV^N\Big(t, \bx - \frac{C_1}{N} \ind \Big)  \\
            &\qquad +  N D_{x^{i}} \cV^N\Big(t, \bx - \frac{C_1}{N} \ind \Big) - D_m \cU\Big(t,m_{\bx - \frac{C_1}{N} \ind}^N,x^i - \frac{C_1}{N}\Big) 
       \\
       & \qquad+ D_m \cU\Big(t,m_{\bx - \frac{C_1}{N} \ind}^N,x^i - \frac{C_1}{N}\Big)  - D_m \cU\big(t,m_{\bx}^N,x^i\big)
       \\
       &\leq \frac{C_2}{N} + \frac{\tilde C}{N} + \frac{LC_1}{N}.
    \end{align*}
    The desired upper bound therefore holds for all $N \ge 1$ upon modifying the constant $C$ if necessary, in a way depending only on $\eps$ and $R$. The proof of the lower bound is analogous. 
\end{proof}

We next use this result to prove a local version of Theorem \ref{thm.main}.

\begin{lem}\label{lem:main_result_local}
    Fix $(t_0,m_0) \in \mcl O$ with $\mcl M_{2q}(m_0) < \infty$. Then there exists an open neighborhood $\mcl R_{t_0,m_0} \subset \mcl O$ of $(t_0,m_0)$ in the topology of $[0,T] \times \mcl P_{2q}(\R)$ and a constant $C > 0$ such that, for all $(\tilde t_0, \tilde m_0) \in \mcl R_{t_0,m_0}$ and $N \in \NN$, the estimate
    \[
        \EE\left[ \sup_{\tilde t_0 \le t \le T} \mbf d_2^2(m^N_{\tilde \bX_t}, \tilde m_t) \right] \le CN^{-1/2}
    \]
    holds, where $\tilde \bX$ and $\tilde m$ denote respectively the open-loop $N$-player MFG equilibrium trajectory and the unique optimal MFC trajectory corresponding to $(\tilde t_0, \tilde m_0)$.
\end{lem}

Before presenting the proof of Lemma \ref{lem:main_result_local}, we explain how it leads to the main theorem.

\begin{proof}[Proof of Theorem \ref{thm.main}]
    Let $2 < q < p/2$, and let $( \mcl R_{t_0,m_0})_{(t_0,m_0) \in \mcl C}$ be the $\mcl P_{2q}$-open sets specified in Lemma \ref{lem:main_result_local}. These sets therefore form a $\mcl P_{2q}$-open cover of $\mcl C$. Because $p > 2q$ and the closed set $\mcl C$ is bounded in $\mcl P_p$, it follows that $\mcl C$ is a compact subset of $\mcl P_{2q}$. The result follows upon taking a finite sub-cover and appealing to the (finitely many) estimates for each such neighborhood given by Lemma \ref{lem:main_result_local}.
\end{proof}

\begin{proof}[Proof of Lemma \ref{lem:main_result_local}]
    Fix $(t_0,m_0) \in \mcl O$ with $\mcl M_{2q}(m_0) < \infty$ and choose
    \begin{equation}\label{Rchoice}
        R := K(1 + \mcl M_q(m_0)^{1/q}),
    \end{equation}
    where $K > 1$ is a constant that will be specified throughout the argument to be sufficiently large depending only on $q$, $T$, and the quantity $C_0$ in \eqref{DpH_bound}. By Lemma \ref{lem:optimal_MFC_moment_bound}, for a sufficiently large such $K$, we have $\sup_{t_0 \le t \le T} \mcl M_q(m_t) \le R^q$.
    
    We next choose  $0 < \eps < 1$ sufficiently small that the conclusion of Lemma \ref{lem.conv1} holds. By \cite[Proposition 6.5]{cjms2023}, we may choose $\eps$ smaller if necessary so that
    \[
        (x,m) \mapsto D_m \cU(t,m,x)
    \]
    is Lipschitz continuous, uniformly over $(t,m,x) \subseteq \cT_{\eps}(t_0, m_0) \times \R$. As a consequence, there exists a function
    \begin{align*}
        b : [0,T] \times \R \times \cP_2(\R) \to \R 
    \end{align*}
    which is bounded by $C_0$ and globally Lipschitz continuous in $(x,m) \in \R \times \mcl P_2(\R)$, uniformly in $t \in [0,T]$, with a Lipschitz constant $L > 0$ depending only on $q$, $T$, $\eps$, and $R$, and which has the property that 
    \begin{align}
    - D_p H\big( x,  D_m\cU(t,m,x) \big) = b(t,x,m) \text{  for  } x \in \RR \text{ and } (t,m) \in \cT_{\eps,R}(t_0,m_0).\label{drift_property}
    \end{align}
    Note then that the optimal trajectory $(m_t)_{t_0 \le t \le T}$ corresponding to $(t_0, m_0)$ satisfies
\begin{align*}
    \partial_t m = \Delta m - \text{div}\big( m b(t,x,m) \big), \quad m_{t_0} =  m_0.
\end{align*}
    
    Next, for some $0 < \delta < \eps$ that will be chosen sufficiently small in a way that depends only on $\eps$, $q$, $C_0$, $T$, and $R$, we set
    \begin{equation}\label{choice_of_neighborhood}
        \mcl R_{t_0, m_0} := \left\{ (t,n) \in [0,T] \times \mcl P_{2q}(\R) : |t - t_0| < \delta, \; \mbf d_{2q}(m_t, n) < \delta \right\}.
    \end{equation}
    It is clear that $\mcl R_{t_0,m_0}$ is open in $[0,T] \times \mcl P_{2q}(\R)$ and contains $(t_0,m_0)$, and, because $\mbf d_{2q}$ dominates $\mbf d_2$ and $\delta < \eps$, we also have $\mcl R_{t_0,m_0} \subset \mcl T_{\eps}(t_0,m_0) \subset \mcl O$.

    Now fix $(\tilde t_0, \tilde m_0) \in \mcl R_{t_0,m_0} \subset \mcl O$ and let $(m'_t)_{\tilde t_0 \le t \le T}$ be the unique solution of
    \begin{equation}\label{m'_equation}
        \partial_t m' = \Delta m' - \text{div}\big( m' b(t,x,m') \big), \quad m'_{\tilde t_0} =  \tilde m_0.
    \end{equation}
    From the definition of $\mcl R_{t_0, m_0}$, note that
    \[
        \mbf d_2(\tilde m_0, m_{\tilde t_0}) \le \mbf d_q(\tilde m_0, m_{\tilde t_0}) \le \mbf d_{2q}(\tilde m_0, m_{\tilde t_0} ) < \delta,
    \]
    which in particular implies
    \[
        \mcl M_q(\tilde m_0)^{1/q} \le \mcl M_q(m_{\tilde t_0})^{1/q} + \delta \le \mcl M_q(m_{\tilde t_0})^{1/q} + 1.
    \]
    Then, in view of Lemma \ref{lem:optimal_MFC_moment_bound}\footnote{Note that the result holds for $(m'_t)$ because the drift $b$ is bounded uniformly by $C_0$.}
    \begin{align*}
        \sup_{\tilde t_0 \le t \le T} \mcl M_q(m'_t)
        &\le K_{q,T,C_0}(\mcl M_q(\tilde m_0) + 1)\\
        &\le 2^{q-1} K_{q,T,C_0}(\mcl M_q(m_{\tilde t_0}) + 1)\\
        &\le C(\mcl M_q(m_0) + 1),
    \end{align*}
    where $C$ depends only on $q$, $T$, and $C_0$.
    We thus find that, choosing $K$ in \eqref{Rchoice} sufficiently large depending only on $q$, $C_0$, and $T$, we have
    \begin{equation}\label{m'_moment_bound}
        \sup_{\tilde t_0 \le t \le T} \mcl M_q(m'_t) < R^q.
    \end{equation}
    Next, for some constant $M > 0$ depending only on $T$ and the Lipschitz constant $L$ for $b$, we have, upon choosing $\delta$ sufficiently small,
    \begin{equation}\label{m'_within_eps}
        \sup_{\tilde t_0 \le t \le T} \mbf d_2(m'_t, m_t) \le C \delta < \frac{\eps}{4}.
    \end{equation}
    Then \eqref{m'_moment_bound} and \eqref{m'_within_eps} together imply that, for all $\tilde t_0 \le t \le T$ we have $(t,m'_t) \in \cT_{\eps, R}(t_0,m_0)$. Combined with \eqref{drift_property}, this implies that, for all $x \in \RR^d$ and $\tilde t_0 \le t \le T$,
    \[
        b(t,x,m'_t) = - D_p H(x, D_m \mcl U(t, m'_t, x)),
    \]
    and therefore $m'_t = \tilde m_t$, the unique optimal MFC trajectory started from $(\tilde t_0, \tilde m_0)$.
    
    Now, as in the statement of the lemma, we let also $(\tilde \bX_t)_{\tilde t_0 \le t \le T}$ be the unique open-loop $N$-player game equilibrium trajectory corresponding to $(\tilde t_0, \tilde m_0)$. That is, $\tilde \bX$ satisfies \eqref{XN.dynamics} with $(t_0,m_0)$ replaced by $(\tilde t_0, \tilde m_0)$. We consider the particle system $\bY^N = \big(Y^{N,1},\ldots,Y^{N,N}\big)$ defined by the dynamics
\begin{align*}
    dY_t^{N,i} = b\big(t, Y_t^{N,i}, m_{\bY_t^N}^N\big) dt + \sqrt{2} dW_t^i, \quad Y_{\tilde t_0}^{N,i} = \xi^i, \quad i = 1,\ldots,N,
\end{align*}
where $(\xi^i)_{i=1}^\infty$ are i.i.d. random variables with distribution $\tilde m_0$. We recall that by a standard synchronous coupling argument using the Lipschitz continuity of $b$ (see e.g. the proof of Theorem 1.10 in \cite{CarmonaLectures}),
\begin{align} \label{carmona.est}
   \E\Big[ \sup_{\tilde t_0 \leq t \leq T} \bd_2^2\big( m_{\bY_t^N}^N, \tilde m_t\big)  \Big] \leq C  \E\bigg[ \int_{\tilde t_0}^T \bd_2^2\big( m_{\bZ_t}^N, \tilde m_t \big) ds \bigg], 
\end{align}
where $m_{\bZ_t}^N = \frac{1}{N} \sum_{i = 1,\ldots,N} \delta_{Z_t^i}$, with $(Z^i)_{i \in \N}$ being i.i.d. processes satisfying 
\begin{align*}
    dZ_t^i = b\big(t, Z_t^i, \tilde m_t \big) dt + \sqrt{2} dW_t^i, \quad Z_{\tilde t_0}^{i} = \xi^i, \quad i = 1,\ldots,N.
\end{align*}
Applying \cite[Theorem 1]{FG} to bound the right-hand-side of \eqref{carmona.est} gives
\begin{align} \label{synchronouscoupling.est}
      \E\Big[ \sup_{\tilde t_0 \leq t \leq T} \bd_2^2\big( m_{\bY_t^N}^N,\tilde m_t\big)  \Big] \leq CN^{-1/2},
\end{align}
where $C$ depends only on $q$ and the uniform bound and Lipschitz constants for $b$, which, in turn, depend on $\eps$ and $R$.

We now aim to compare $\bY$ to the open-loop equilibrium state process $\tilde \bX$. Define
\begin{align*}
    &\tau_X = \inf \Big\{ t \in [\tilde t_0,T] : (t,m_{\tilde \bX_t}^N) \notin \cT_{\eps, R}(t_0,m_0) \Big\},\\
    &\tau_Y = \inf \Big\{ t \in [\tilde t_0,T] : (t,m_{\bY_t}^N) \notin \cT_{\eps/2, R-1}(t_0,m_0) \Big\},
\end{align*}
as well as $\tau = \tau_X \wedge \tau_Y$.
Then, we write the dynamics of $\tilde \bX^N$ as 
\begin{align*}
    d\tilde X_t^{N,i} = \Big( b\big( t, \tilde X_t^{N,i}, m_{\tilde \bX_t^N}^N \big) + E_t^{N,i} \Big) dt + \sqrt{2} dW_t^i, 
\end{align*}
with 
\begin{align*}
    E_t^{N,i} = - D_p H\big(\tilde X_t^{N,i},  u^{N,i}(t,\tilde \bX^N_t) \big) - b\big(t,\tilde X_t^{N,i},m_{\tilde \bX_t^N}^N \big).
\end{align*}
Thanks to Lemma \ref{lem.conv1}, there exists a constant $C > 0$ such that, for all $t \in [\tilde t_0,T]$,
\begin{align*}
    \norm{ E^{N,i}_t 1_{t \leq \tau} }_{\infty} \leq  \norm{ \Big| D_p H\big(\tilde X_t^i,  u^{N,i}(t,\tilde \bX_t) \big) -  D_p H\big(\tilde X_t^i, D_m \cU\big(t,m_{\tilde \bX_t}^N, \tilde X_t^i\big) \Big| 1_{t \leq \tau} }_{\infty} \leq C/N.
\end{align*}
As a consequence, setting 
\begin{align*}
    \Delta_t^{N,i} = \tilde X_t^{N,i} - Y_t^{N,i}, 
\end{align*}
and using the Lipschitz continuity of $b$, we have
\begin{align} \label{Delta.dynamics}
    d\Big( \frac{1}{2} \sum_{i = 1}^N |\Delta_t^{N,i}|^2 \Big) &= \sum_{i = 1}^N \Delta_t^{N,i} \Big( b\big(t, \tilde X_t^{N,i}, m_{\tilde \bX_t^N}^N\big) - b\big(t,Y_t^{N,i}, m_{\bY_t^N}^N\big) + E_t^{N,i} \Big) dt 
  \nonumber  \\
    &\leq C \sum_{i = 1}^N \Big( |\Delta_t^{N,i}|^2 + |E_t^{N,i}|^2 \Big) dt, 
\end{align}
and so Gr\"onwall's inequality implies that
\begin{align*}
    \norm{ \sup_{\tilde t_0 \leq t \leq \tau} \sum_{i = 1}^N |\Delta_t^{N,i}|^2 }_{\infty} \leq C \sup_{\tilde t_0 \le t \le T} \sum_{i = 1}^N \norm{ E_t^{N,i} 1_{t \leq \tau} }_{\infty}^2 \leq C/N.
\end{align*}
We deduce that, for $N$ large enough (depending on $\eps$ and $R$), we have the implication
\begin{align} \label{stoppingtime.implication}
    \tau_Y = +\infty \implies \tau_X = + \infty.
\end{align}
We next estimate the probability that $\tau_Y < \infty$. From the boundedness of $b$, we have, for some constant $C > 0$ depending only on $C_0$, $q$, and $T$,
\begin{align*}
    \sup_{\tilde t_0 \leq t \leq T} \frac{1}{N} \sum_{i = 1}^N \big|Y_t^{N,i}\big|^q 
    \leq C \Big\{ 1 + \frac{1}{N} \sum_{i = 1}^N \Big(\sup_{\tilde t_0 \leq t \leq T} |W_t^i|^q \Big) + \frac{1}{N} \sum_{i = 1}^N |\xi^i|^q \Big\}, 
\end{align*}
and therefore
\begin{align*}
    &\bP\Big[ \sup_{\tilde t_0 \leq t \leq T} \frac{1}{N} \sum_{i = 1}^N \big|Y_t^{N,i}\big|^q  > (R -1)^q \Big] \\
    &\leq \bP\Big[\frac{1}{N} \sum_{i = 1}^N  \Big(\sup_{\tilde t_0 \leq t \leq T}  |W_t^i|^q \Big) > \frac{(R-1)^q - C}{2C} \Big] + \bP\Big[ \frac{1}{N} \sum_{i = 1}^N \big|\xi^i\big|^q > \frac{(R-1)^q - C}{2C} \Big].
\end{align*}
If $K$ in \eqref{Rchoice} is chosen sufficiently large with respect to $q$, $C_0$, and $T$, then 
\[
    \frac{(R-1)^q - C}{2C} > \mcl M_q(\tilde m_0)
    \quad \text{and} \quad
    \frac{(R-1)^q - C}{2C} > 
     \EE\Big[ \sup_{\tilde t_0 \le t \le T} |W_t|^q\Big].
\]
Then, because $m_0 \in \mcl P_{2q}(\R)$ and $\mbf d_{2q}(m_0, \tilde m_0) < 1$, we have $\mcl M_{2q}(\tilde m_0)^{1/2q} \le \mcl M_{2q}(m_0)^{1/2q} + 1$. It follows by Chebyshev's inequality and the independence of the $(\xi^i)_{i=1}^N$ and the $(W^i)_{i=1}^N$ that
\[
    \bP\Big[ \sup_{\tilde t_0 \leq t \leq T} \frac{1}{N} \sum_{i = 1}^N \big|Y_t^{N,i}\big|^q  > (R -1)^q \Big] \le \frac{C}{N},
\]
where now $C$ may depend on $\mcl M_{2q}(m_0)$. Combined with \eqref{m'_within_eps} and \eqref{synchronouscoupling.est}, recalling that $m' = \tilde m$, this implies, for sufficiently large $N$, that 
\begin{align*}
    \bP\big[ \tau_Y < +\infty \big] \leq C N^{-1/2}.
\end{align*}
Now, using the boundedness of $\Delta^{N,i}$ (which follows from the boundedness of the drifts of both $\bY$ and $\tilde \bX$; see Remark \ref{rem:bX_bounded}), the fact that $\sum_i |\Delta^{N,i}|^2 \leq C/N$ on $\{ t < \tau \}$, and the implication \eqref{stoppingtime.implication}, we find
\begin{align*}
    \EE\Big[ \sup_{\tilde t_0 \leq t \leq T} \mbf d_2^2(m^N_{\tilde \bX_t}, m^N_{\bY_t} )\Big]\leq
    \E\Big[  \sup_{\tilde t_0 \leq t \leq T} \frac{1}{N} \sum_{i = 1}^N |\Delta_t^{N,i}|^2  \Big] \leq C/N^2 + C \bP \big[ \tau_Y < + \infty \big] \leq CN^{-1/2}.
\end{align*}
We conclude upon combining this estimate with \eqref{synchronouscoupling.est}.
\end{proof}

\section{An example}

\label{sec:Example}

The purpose of this section is to identify an example of submodular potential mean field game and an initial condition $(t_0,m_0) \in \cO$ such that there are multiple mean field equilibria for the MFG (with initial condition $(t_0,m_0)$), despite the uniqueness of a minimizer for the corresponding MFC problem and the stability of that minimizer (by the definition of $\cO$). 

We continue to focus on the case $d = 1$, and for convenience use the shorthand
\[
    \oline{m} = \int_\R y\, m(dy) \quad \text{for } m \in \mcl P_2(\RR).
\]
We consider the example in which, for $x,a \in \RR$ and $m \in \mcl P_2(\RR)$,
\[
    L(x,a) = \frac{1}{2} |a|^2, \quad \mcl F \equiv 0,  \quad \text{and} \quad \mcl G(m) = \mcl G_0(\oline m)
\]
for some function $\mcl G_0 \in C^3(\RR ; \RR)$ with $\mcl G_0'$, $\mcl G_0''$, and $\mcl G_0^{(3)}$ bounded and continuous. Let us also define $G_0 = \mcl G_0'$, so that
\[
    \frac{\partial \mcl G}{\partial m}(m,x) = G_0(\oline{m}) \left( x - \oline{m} \right),
\]
where we here use the normalizing convention that $\int_\RR \frac{\del \cG}{\del m}(m, x) m(dx) = 0$.

\begin{rmk}
    Observe that $\mcl G$ does not strictly satisfy the regularity conditions in Assumption \ref{assump.regularity}, since $\frac{\del^i\mcl G}{\del m^i}(m,x)$ is unbounded in $x$ for $i \ge 1$. The example is nevertheless instructive, since, due to the simple structure of the data, the region in which a unique MFC optimizer exists can be explicitly characterized, and examples for which multiple MFG equilibria exist can be explicitly constructed. We expect that by further modifying this construction, it should be possible to produce a similar example which does strictly satisfy Assumption \ref{assump.regularity}, and for which similar conclusions hold.
\end{rmk}

\begin{lem}\label{lem:MFG_example_fixedpoint}
    Given $(t_0,m_0) \in [0,T] \times \mcl P_2(\RR)$, $m^* = (m^*)_{t_0 \leq t \leq T}$ is an equilibrium for the mean field game described in \eqref{def.finitedimcontrol}-\eqref{def.finitedimcontrol2} if and only if there is a constant $a^* \in \R$ such that the corresponding optimal control $\alpha^*$ satisfies $$\alpha^*(t,x) = a^*, \quad dt \otimes m_t^*(dx) \text{ a.e.,}$$
    and
    \begin{equation}\label{MFNE:fixed_point}
	   a^* + G_0 \big( \oline{m}_0 + a^*(T-t_0) \big) = 0.
    \end{equation}
\end{lem}

\begin{proof}
Consider the controlled dynamics given by the equation \eqref{def.finitedimcontrol2}. Set $Z^\alpha_t = \EE[ X^{\alpha}_t]$, so that
\begin{equation}\label{Zalpha_expression}
	Z^\alpha_T = \oline{m}_0 + \EE\left[ \int_{t_0}^T \alpha(t,X_t) dt \right].
\end{equation}
If $m^*$ is a mean-field Nash equilibrium, then the corresponding optimal control $\alpha^*(t,x)$ minimizes
\begin{align*}
	\alpha \mapsto J_{t_0,m_0}(\alpha, m^*) +  \left( \oline{m^*_T} - \ov{m}_0 \right) G_0(\oline{m^*_T}) &= 
    \EE\left[ \int_{t_0}^T \frac{1}{2} |\alpha(t,X_t)|^2 dt + G_0(\oline{m^*_T})X^\alpha_T \right] - \oline{m}_0 G_0(\oline{m^*_T})\\
    &= \EE\left[ \int_{t_0}^T \frac{1}{2} |\alpha(t,X_t)|^2 dt\right] + G_0(\oline{m^*_T})( Z^\alpha_T  - \oline{m}_0 ) \\
    &= \EE\left[ \int_{t_0}^T \left( \frac{1}{2} |\alpha(t,X_t)|^2 + G_0(\oline{m^*_T}) \alpha(t,X_t) \right)dt \right].
\end{align*}
Jensen's inequality implies that $\alpha^*$ must be constant on $[0,T] \times \RR$, and more precisely
\[
	\alpha^*(t,x) = a^* \coloneqq  - G_0(\oline{m^*_T}) \quad \text{for all } (t,x) \in [0,T] \times \RR.
\]
Combining this with \eqref{Zalpha_expression} leads to the fixed point problem \eqref{MFNE:fixed_point}.
\end{proof}

We now turn to the associated mean field control problem. Define, for $t_0 \in [0,T]$ and $z_0, a \in \RR$,
\begin{equation}\label{reduced_MFC_cost}
    \oline{J}_{t_0,z_0}(a) = \frac{(T-t_0) a^2 }{2} + \mcl G_0\big(z_0 + a(T-t_0) \big).
\end{equation}

\begin{lem}\label{lem:MFC_example_characterization}
    Let $(t_0,m_0) \in [0,T] \times \mcl P_2(\RR)$. Then $(m^*,\alpha^*)$ is an optimizer for the mean field control problem \eqref{def.cU} if and only if $\alpha^*(t,x) = a^*$ $dt \otimes m_t(dx)$-a.e., where $a^*$ is a minimizer of the function $\oline{J}_{t_0, \ov{m}_0}$. Moreover,
    \[
        \mcl O = 
        \left\{ (t_0,m_0) \in [0,T] \times \mcl P_2(\R) : \oline{J}_{t_0, \ov{m}_0} \text{ has a unique minimizer $a^*$ and } \frac{\partial^2\oline{J}_{t_0,\ov{m}_0}}{\partial a^2}(a^*) > 0 \right\}.
    \]
\end{lem}

\begin{rmk}
    Observe that critical points of $\oline{J}_{t_0,\ov{m}_0}$ correspond to solutions of \eqref{MFNE:fixed_point}, and so in this example we recover the fact that optimizers for the MFC problem lead to equilibria for the MFG, while MFG equilibria that do not minimize \eqref{reduced_MFC_cost} may exist in general. Also, even for $(t_0, m_0) \in \mcl O$, the funcional $\oline{J}_{t_0, \ov{m}_0}$ may have critical points (hence MFG equilibria) other than the unique global minimizer.
\end{rmk}

\begin{proof}[Proof of Lemma \ref{lem:MFC_example_characterization}]
    The cost functional here takes the form
    \begin{equation}\label{MFC:costexample}
	   J_{t_0,m_0}(\alpha) = \EE\left[ \frac{1}{2} \int_{t_0}^T |\alpha(t,X_t)|^2 dt + \mcl G_0(\EE[X^\alpha_T]) \right]
    \end{equation}
    with the same controlled dynamics \eqref{def.finitedimcontrol2}. A similar argument using Jensen's inequality once again implies that minimizers must be constant, and then \eqref{MFC:costexample} reduces immediately to \eqref{reduced_MFC_cost}. In particular, we see that $\ov{J}_{t_0,\ov{m}_0}$ has a unique minimizer if and only if $J_{t_0,m_0}$ has a unique minimizer.

    Now let $(t_0, m_0) \in [0,T] \times \mcl P_2(\RR)$. Let $(m^*, \alpha^*)$ be a minimizer with $\alpha^*(t,x) = a^*$. To complete the proof, it remains to show that $(m^*,\alpha^*)$ is stable if and only if $\frac{\partial^2\oline{J}_{t_0,\ov{m}_0}}{\partial a^2}(a^*) > 0$. To this end, we consider the forward-backward system
\begin{equation}\label{MFC:FBsystem_example}
	\begin{dcases}
		-\del_t v  - \del_{xx} v + \frac{1}{2} |\del_x v|^2 = 0, & v(T, x) = (x - \oline{m_T})G_0(\oline{m_T}), \\
		\del_t m - \del_{xx} m - \del_x(m \partial_x v) = 0, & m(t_0) = m_0
	\end{dcases}
\end{equation}
along with the associated linearized system
\begin{equation}\label{linearized_system_example}
	\begin{dcases}
		-\del_t z - \del_{xx} z +  (\del_x v)(\del_x z) = 0, & z(T,x) = \big[ (x - \oline{m_T}) G_0'(\oline{m_T}) - G_0(\oline{m_T}) \big] \oline{\mu_T}, \\
		\del_t \mu - \del_{xx}\mu - \del_x(\mu \del_x v) -  \del_x(m \del_x z) = 0, & \mu_{t_0} = 0.
	\end{dcases}
\end{equation}
From the equation solved by $v$, it is easy to see that $v(t,\cdot)$ will be affine with a slope that is constant in $t$, i.e. $\del_x v(t,x) = G_0(\oline{m_T})$ for all $t$. Then the barycenter $\oline{m_t}$ of $m_t$ will move at speed $a^* = - G_0(\oline{m_T})$. 

Turning to the linearized system, we similarly see that $z$ will be affine with $\del_x z(t,x) = G_0'(\oline{m_T}) \oline{\mu}_T$ for all $t$. Then the barycenter $\oline{\mu_t}$ of $\mu_t$ satisfies
\begin{align}
\notag	\frac{d}{dt} \oline{\mu_t} &= \frac{d}{dt} \int_{\R} x \mu_t(dx) = - \int_{\R}  \Big[ \partial_x v \mu_t(dx) + \partial_x z m_t(dx) \Big] 
    \\
    &= - G_0(\ov{m_T}) \int_{\R} \mu_t(dx) - G_0'(\ov{m_T}) \ov{\mu_T} \int_{\R} m_t(dx)= - G_0'(\ov{m_T}) \ov{\mu_T}, \label{eq:togetbackto - 11/08}
\end{align}
where we used the fact that $\int_{\R} m_t(dx)$ and $\int_{\R} \mu_t(dx)$ are constant in time. 
We next use the identity 
\begin{align*}
    \frac{\partial^2 \ov{J}_{t_0,z_0}}{\partial a^2} \big(t_0, a\big) = (T-t_0) + (T-t_0)^2 G_0'\big(z_0 + a(T-t_0) \big)
\end{align*} to deduce that
\[
    \oline{\mu_T} = - G_0'(\ov{m_T}) \ov{\mu_T}(T-t_0) = \ov{\mu_T} - \frac{1}{T-t_0} \frac{\partial^2 \ov{J}_{t_0,\ov{m}_0}}{\partial a^2}(t_0,a^*) {\ov{\mu_T}} . 
\]
If $ \frac{\partial^2 \ov{J}_{t_0,\ov{m}_0}}{\partial a^2}(t_0,a^*) > 0$, then this forces $\oline{\mu_T} = 0$, hence, by \eqref{eq:togetbackto - 11/08} $\oline{\mu_t} = 0$ for all $t \in [t_0,T]$. Thus $z(T,x) = 0$, so that $z \equiv 0$. It follows that $(t_0, m_0) \in \mcl O$. 

On the other hand, suppose that $ \frac{\partial^2 \ov{J}_{t_0,\ov{m}_0}}{\partial a^2}(t_0,a^*)  = 0$. Then, for any $\beta \ne 0$, set 
\begin{align*}
    z(t,x) = \beta \Big[ (x - \ov{m_T}) G_0'(\ov{m_T}) - G_0(\ov{m_T}) \Big] - \beta (T-t) G_0(\ov{m_T}) G_0'(\ov {m_T}), 
\end{align*}
and let $\mu$ be the solution of 
\begin{align*}
    \partial_t \mu - \partial_{xx} \mu - \partial_x\big(\mu \partial_x v \big) - \partial_x\big(m \partial_x z \big) = \partial_t \mu - \partial_{xx} \mu - G_0(\ov{m_T})  \partial_x \mu  - \beta G_0'(\ov{m_T}) \partial_x m  = 0, \quad \mu_{t_0} = 0.
\end{align*}
Then, one can follow the computations above to check explicitly that 
\begin{align*}
    \ov{\mu_T} = - \beta (T-t_0) G_0'(\ov{m_T}) = \beta \Big[1 - \frac{1}{T-t_0} \frac{\partial^2 \ov{J}_{t_0,\ov{m_T}}}{\partial a^2}(t_0, a^*) \Bigr] = \beta, 
\end{align*}
and thus $(z,\mu)$ is a non-zero solution to \eqref{linearized_system_example}. Thus, $(t_0, m_0) \notin \mcl O$.
\end{proof}
We now fix a function $\varphi \in C^1(\R)$ satisfying
\begin{enumerate}
    \item $\phi \geq 0$, and $\big\{ \phi > 0 \big\} = (-1,0)$,
    \item $\int_{-1}^0 \phi(z) dz = 1$, 
    \item $\phi$ is symmetric about $z = -\frac{1}{2}$, and satisfies $\phi' > 0$ in $(-1,-1/2)$.
\end{enumerate}
We note that the symmetry about $z = -\frac{1}{2}$ and the condition $\int_{-1}^0 \phi(z) dz = 1$ together imply
\begin{align} \label{varphi.prop}
    \int_{-1}^0 \int_w^0 \phi(r) dr dw = \int_{-1}^0 r \phi(r) dr = - \frac{1}{2}.
\end{align}
Using the properties of $\varphi$ (including \eqref{varphi.prop}), one can check that the function $G_0 : \R \to \R$ defined by
\[
    \mcl G_0(z) = 
    \begin{dcases}
        z + \frac{1}{2} & \text{if } z \le -1,\\
        - \int_z^0 \int_w^0 \varphi(r)dr dw  & \text{if } -1 < z < 0, \\
        0 & \text{if } z \ge 0.
    \end{dcases}
\]
is $C^3$ with bounded derivatives up to order $3$, nondecreasing, and concave.

In order to avoid the small-time regime in which there exist a unique minimizer of the mean-field control problem that coincides with the unique mean-field Nash equilibrium, we assume that $T > 1$.

\begin{lem}\label{lem:example_summary}
    Assume that $T > 1$, $0 \le t_0 < T - 1$, and $0 < \ov{m_0} < T - t_0 - 1$. Then there are three solutions to the fixed-point problem \eqref{MFNE:fixed_point}: $a^* = -1$, $a^* = 0$, and exactly one more value $a^* \in (-1,0)$. Moreover, 
    \begin{align*}
        &\mcl O \cap \left\{ (t_0,m_0) : 0 < t_0 < T - 1 , \; 0 < \ov{m}_0 < T - t_0 - 1 \right\}\\
        &=
        \left\{ (t_0, m_0) : 0 < t_0 < T - 1 , \; \ov{m}_0 \in \left( 0 , T - t_0 - 1 \right) \backslash \left\{ \frac{T - t_0 - 1}{2} \right\} \right\},
    \end{align*}
    and, for every $(t_0, m_0) \in \mcl O$ with $t_0 < T - 1$ and $0 < \ov{m}_0 < T - t_0 - 1$, the unique optimizer $a^* = a^*_{t_0, m_0}$ from Lemma \ref{lem:MFC_example_characterization} satisfies
    \[
        a^*_{t_0,m_0} = 
        \begin{dcases}
            -1 & \text{if } \ov{m}_0 < \frac{T - t_0 - 1}{2}, \\
            0 & \text{if } \ov{m}_0 > \frac{T - t_0 - 1}{2}.
        \end{dcases}
    \]
\end{lem}

\begin{rmk}
    The above result states that, if $(t_0, m_0)$ is such that
    \[
        0 < t_0 < T - 1 \quad \text{and} \quad \ov{m}_0 \in \left( 0, T - t_0 - 1 \right) \backslash \left\{ \frac{T - t_0 - 1}{2} \right\},
    \]
    then $(t_0, m_0) \in \mcl O$, and yet there exist three mean field Nash equilibria, including both $\alpha^* = -1$ and $\alpha^* = 0$. 
\end{rmk}

\begin{rmk}
    Previous studies of MFG in a submodular regime have proposed alternative selection principles by choosing the maximal or minimal equilibrium, e.g. \cite{MouZhangminimal} discusses this perspective in the context of the master equation. Based on the above result, the mean-field limit does not consistently choose either the maximal or the minimal equilibrium ($-1$ in some cases, $0$ in others).
\end{rmk}

\begin{proof}[Proof of Lemma \ref{lem:example_summary}]
    First, using the fact that 
    \begin{align*}
        0 < \ov{m}_0 < T-t_0 - 1, \quad G_0(z) = 1 \text{ for } z < -1, \quad G_0(z) = 0 \text{ for } z > 0,
    \end{align*}
    one can check explicitly that $a^* = -1$ and $a^* = 0$ are both solutions of the fixed-point problem \eqref{MFNE:fixed_point}.
    
    Since $0 \leq G_0(z) \leq 1$ for all $z$, there can be no solutions to \eqref{MFNE:fixed_point} in $\R \setminus [-1,0]$. We now argue that there is exactly one solution $a^* \in (-1,0)$ to \eqref{MFNE:fixed_point}. We begin by making the change of variables 
    \begin{align*}
        z = \ov{m}_0 + a (T-t_0)
    \end{align*}
    to see that fixed points of \eqref{MFNE:fixed_point} are of the form
    \begin{equation}\label{char_slope}
       a^* = \frac{z^* - \oline{m}_0}{T - t_0},
    \end{equation}
    where $z^* \in \RR$ is a 
   root of the function
    \[
        q_{t_0,m_0}(z) = G_0(z) + \frac{z - \ov{m}_0}{T-t_0} .
    \]
    In view of the fact that $\varphi$ is symmetric about $z = 1/2$ and non-negative, and $\int_{-1}^0 \varphi(z) = 1$, the function $\varphi$ must satisfy $\varphi(-1/2) > 1$, and, along with the monotonicity properties of $\varphi$, this means that, given any $t < T - 1$, we can implicitly define $z_{\pm}(t)$ such that
\begin{equation}\label{other_MFNE_interval}
    -1 < z_-(t) < z_+(t) < 0 \quad \text{and} \quad \left\{ z : \varphi(z) > \frac{1}{T-t} \right\} = (z_-(t), z_+(t)).
\end{equation}
    Observe then that 
    \[
        q_{t_0, m_0}(-1) \in \left[0, 1 - \frac{1}{T-t_0} \right] \quad \text{and} \quad
        q_{t_0,m_0}(0) \in \left[ - \left(1 - \frac{1}{T-T_0} \right), 0 \right],
    \]
    and, since
    \[
        q_{t_0,m_0}'(z) = - \varphi(z) + \frac{1}{T-t_0}, \quad z \in (-1,0), 
    \]
    $q_{t_0,m_0}$ is strictly decreasing in the interval $(z_-(t_0), z_+(t_0)) \subset (-1,0)$ and is strictly increasing in $(-1, z_-(t_0))$ and $(z_+(t_0),0)$. These facts imply that $q_{t_0,m_0}$ has exactly one root in the interval $(-1,0)$. Indeed, notice that because $q_{t_0,m_0}$ is increasing on $(-1,z_-) \cup (z_+, 0)$, we have $q_{t_0,m_0}> q_{t_0,m_0}(0) \geq 0$ on $(-1,z_-]$, while $q_{t_0,m_0} < q_{t_0,m_0}(0) \leq 0$ on $(z_+,0]$. Thus there are no roots on $(-1,0) \setminus (z_-,z^+)$. Meanwhile, the existence and uniqueness of a root in $(z_-, z^+)$ is clear from  the fact that $q_{t_0,m_0}$ is strictly decreasing on this interval, with $z_{t_0,m_0}(z_-) > 0$ and $z_{t_0,m_0}(z_+) < 0$.
    
    At this stage, we have shown that $q_{t_0,m_0}$ has exactly one root in $z^*$ in the interval $(-1,0)$. Setting $a^* = \frac{z^* - \ov{m}_0}{T-t_0}$,
    some algebra (using the bounds on $\ov{m}_0$) shows that $a^*\in (-1,0)$ also, and by design $a^*$ is a solution of \eqref{MFNE:fixed_point}. Meanwhile, if $b^* \in (0,1)$ is another solution of \eqref{MFNE:fixed_point}, and we set $y^* = \ov{m}_0 + b^*(T-t_0)$, then $y^*$ is a also in $(-1,0)$ (because $0 < G_0(z) < 1 \implies z \in (-1,0)$, and yields a distinct root of $q_{t_0,m_0}$, which contradicts the uniqueness of $z^*$. Thus, we deduce that there is a unique solution $a^* \in (-1,0)$ of \eqref{MFNE:fixed_point}. This concludes the proof of the characterization of the three MFNE.

    We now turn to the characterization of $(t_0,m_0) \in \mcl O$ when $t_0 < T-1$ and $0 < \ov{m}_0 < T - t_0 - 1$. By Lemmas \ref{lem:MFG_example_fixedpoint} and \ref{lem:MFC_example_characterization}, this consists of checking when there is a unique global minimizer of the function $\oline{J}_{t_0, \ov{m}_0}$ among the three Nash equilibria found above, and whether this unique minimizer is stable. Note first that
    \[
        \frac{\partial^2 \oline{J}_{t_0, \ov{m}_0}}{\partial a^2} (a) = T - t_0 - (T-t_0)^2 \varphi(\ov{m}_0 + a(T-t_0)),
    \]
    and so, if $\alpha^*(t,x) = a^*$ is the MFNE lying in the interval $(-1,0)$, which means that $z^* = \ov{m}_0 + \alpha^*(T - t_0)$ lies in the interval $(z_-(t_0), z_+(t_0))$, then
    \begin{align*}
        \frac{\partial^2 \oline{J}_{t_0, \ov{m}_0}}{\partial a^2} (a^*)
        &= T-t_0 - (T-t_0)^2 \varphi(z^*)\\
        &< T - t_0 - (T-t_0)^2 \cdot \frac{1}{T-t_0} = 0.
    \end{align*}
    This means that a local maximum is attained at $a^*$, and so $a^*$ is ruled out as a minimizer. On the other hand, using the fact that $\ov{m}_0 - (T - t_0) \le -1$, observe that
    \[
        \frac{\partial^2 \oline{J}_{t_0, \ov{m}_0}}{\partial a^2} (-1) =   \frac{\partial^2 \oline{J}_{t_0, \ov{m}_0}}{\partial a^2} (0) = T - t_0 > 0
    \]
    while
    \[
        \oline{J}_{t_0, \ov{m}_0}(-1) = \ov{m}_0 - \frac{T - t_0 - 1}{2} \quad \text{and} \quad
        \oline{J}_{t_0, \ov{m}_0}(0) = 0.
    \]
    Therefore, only one strict minimizer exists exactly when $\ov{m}_0 \ne \frac{T - t_0 - 1}{2}$, and whether the minimum is attained at $-1$ or at $0$ is determined exactly as in the statement of the lemma.
\end{proof}

\section{Generalizations to $d > 1$}\label{sec:multid}
We have focused on the case $d = 1$ in this paper in order to simplify the presentation. However, the results of this paper continue to hold when $d > 1$ under appropriate assumptions on the data, which we now briefly outline. The central idea is to identify situations in which the stability results from Section \ref{sec:stability}, or from \cite[Section 5]{LionsSeeger}, can be applied.

\subsection{Submodularity when $d > 1$}
We first require a multi-dimensional generalization of the submodularity assumption. First, given $m, m' \in \mcl P_2(\RR^d)$, we say $m \steq m'$ ($m'$ stochastically dominates $m$) if
\[
    m'\left( \prod_{k=1}^d (-\infty, a_k] \right)
    \le m\left( \prod_{k=1}^d (-\infty, a_k] \right) \quad \text{for all }a_1,a_2,\ldots, a_d \in \RR.
\]

\begin{defn}\label{defn:submodular_multid}
    A function $\Phi: \RR^d \times\mcl P_2(\RR^d) \to \RR$ is submodular if, for each $x,x' \in \RR^d$ and $m, m' \in \mcl P_2(\RR^d)$ such that
    \[
        x' \ge x \text{ and } m' \steq m,
    \]
    we have
    \begin{align} \label{decreasing.diff.multid}
        \Phi(x', m') - \Phi(x, m') \leq \Phi(x',m) - \Phi(x,m).
    \end{align}
\end{defn}
Here, given $x,x' \in \RR^d$, $x \le x'$ means $x_k \le x_k'$ for all $k = 1,2,\ldots, d$.

\begin{rmk}
    A simple adaptation of Lemma \ref{lem.equiv} shows that if $\Phi(x,m) = \frac{\delta \Psi}{\delta m}$ for some $\cC^2$ function $\Psi : \cP_2(\R) \to \R$, then $\Phi$ is submodular in the sense of Definition \ref{defn.submodular} if and only if each component of the matrix $D_{mm} \Psi(m,x,y)$ is non-positive, for each $(m,x,y) \in \cP_2(\R^d) \times \R^d \times \R^d$. 
\end{rmk}

\subsection{Assumptions and main result}
We now discuss general assumptions on the data when $d > 1$. First, throughout this section, we will at least assume the following on the cost functionals $F$ and $G$ as a multi-dimensional generalization of Assumption \ref{assump.submodular}.

\begin{assumption}\label{assump:FG_multid}
    $F$ and $G$ are submodular in the sense of Definition \ref{defn:submodular_multid}, and moreover,
    \[
        \del_{x_k} \del_{x_\ell} F \le 0, \quad \del_{x_k} \del_{x_\ell} G \le 0
        \quad \text{for }k, \ell \in \{1,2,\ldots, d\}, \; k \ne \ell.
    \]
\end{assumption}

We now discuss assumptions on the Lagrangian $L$, or equivalently, on the Hamiltonian $H$.

\subsubsection{Separated structure}
We suppose first that the Lagrangian takes a separated form in each of the variables $(x_k,p_k)$, $k = 1,2,\ldots, d$.
\begin{assumption}\label{assump:separated_Lagrangian}
    There exist functions $L_k: \RR \times \RR \to \RR$, $k = 1,2,\ldots, d$ satisfying the regularity and growth conditions in Assumption \ref{assump.regularity} such that
    \[
        L(x,a) = \sum_{k=1}^d L_k(x_k,a_k), \quad x,a \in \RR^d.
    \]
\end{assumption}
It is easy to see that, for such a Lagrangian, the Hamiltonian takes the form
\[
    H(x,p) = \sum_{k=1}^d H_k(x_k,p_k), \quad x,p \in \RR^d,
\]
where $H_k(x,p) = \sup_{a \in \RR} (-a  p - L_k(x,a))$ for $x,p \in \RR$. As an example, we may take, for some smooth functions $A_k,B_k: \RR \to \RR$, $k = 1,2,\ldots, d$, with $A_k$ bounded from below, 
\begin{equation}\label{quadratic_test_case}
    L(x,a) =  \sum_{k=1}^d \left( \frac{1}{2} A_k(x_k) |a_k|^2 + B_k(x_k) \right) \quad \Rightarrow \quad H(x,p) =  \sum_{k=1}^d\left( \frac{1}{2A_k(x_k)} |p_k|^2 - B_k(x_k) \right).
\end{equation}

The relevant systems in Section \ref{sec:stability} now have dimension $n = Nd$, indexed by $$\big\{j = (i,k) : i = 1,2,\ldots, N, \; k = 1,2,\ldots, d \big\}.$$ The unknowns in the system are
\[
    u^j = ND_{x^i_k}\mcl V^N \quad \text{and} \quad \tilde u^j = u^{i,k}(t,x)
\]
with data $(f,g,u_T)$ and $(\tilde f, \tilde g, \tilde u_T)$ respectively, where
\begin{align*}
        f^{i,k}(x^{i,k},u^{i,k}) = \tilde f^{i,k}(x^{i,k},u^{i,k}) = H^k_p(x^{i,k}, u^{i,k}),
\end{align*}
while
\begin{align*}
        g^{i,k}(x,u^{i,k}) = H^k_{x_k}(x^{i,k}, u^{i,k}) - \del_{x_k} F(x^i,m^N_\bx), \quad \text{and} \quad
        \tilde g^{i,k}(x,u^i) = H^k_{x_k}(x^{i,k}, u^{i,k}) - \del_{x_k}F(x^i, m^{N, -i}_\bx),
\end{align*}
and finally
\[
    u^{i,k}_T(\bx) = \del_{x_k} G(x^i,m^N_\bx) \quad \text{and} \quad \tilde u^{i,k}_T(\bx) = \del_{x_k} G(x^i,m^{N,-i}_\bx).
\]
Taking Assumption \ref{assump:FG_multid} thus allows to invoke Lemma \ref{lem:stability} as a means of proving Proposition \ref{prop.mainest} in this case.

\subsubsection{General Lagrangians}
We now turn to more general Lagrangians/Hamiltonians that do not satisfy the separated structure \eqref{assump:separated_Lagrangian}. In this case, the difficulty is that $u^j = u^{i,k}$ and $\tilde u^j = ND_{x^i_k} \mcl V^N$ now satisfy systems of the form
\[
    -\del_t u^j - \sum_{k=1}^n \del_{kk} u^j + \sum_{k=1}^d f^k(\bx,\bu)\del_{x_k} u^j + g^j(\bx, \bu) = 0,
\]
which are no longer of the form \eqref{eq:general_system}, since now the coefficient functions $f^j$ and $g^j$ may all depend on $x^k$ and $u^k$ for $k \ne j$. Such systems were studied in generality in \cite[Section 5]{LionsSeeger}. For such systems, it appears one needs $\del_j u^i_T \le 0$ to hold for \textit{all} $i,j \in \{ 1,2,\ldots, n\}$ in order to propagate these signs for all $t < T$ (cf. \cite[Proposition 5.1]{LionsSeeger}). To that end, we state here the assumptions on $H$, $F$, and $G$ that allow for the propagation of such estimates, as well as analogous comparison and stability results that lead to Proposition \ref{prop.mainest}. These come from translating the assumptions in \cite[(5.3)]{LionsSeeger} to this particular setting, which leads to\footnote{Observe that the functions $f$ and $g$ in \cite[(5.3)]{LionsSeeger} correspond to $-f$ and $-g$ in the system \eqref{eq:general_system} above.}
\[
    \del_{x_i} f^j \le 0 \quad \text{and} \quad \del_{u_i} g^j \le 0 \quad \text{for } i \ne j
\]
and
\[
    \del_{x_i} g^j \ge 0 \quad \text{and} \quad \del_{u_i} f^j \ge 0 \quad \text{for \textit{all} } i,j.
\]
Recall that we index by $j = (i,k)$, $i = 1,2,\ldots, N$ and $k = 1,2,\ldots,d$, and take the resulting data
\[
    f^j(\boldsymbol x,\boldsymbol u) = \tilde f^j(\boldsymbol x,\boldsymbol u) = D_{p_k} H(x^i, u^i),
\]
\[
    g^j(\boldsymbol x, \boldsymbol u) = D_{x_k} H(x^i, u^i) - D_{x^k} F(x^i, m^N_\bx), 
    \quad
    \tilde g^j(\boldsymbol x, \boldsymbol u) = D_{x_k} H(x^i, u^i) - D_{x^k} F(x^i, m^{N,-i}_\bx),
\]
and
\[
    v^{i,k}_T(\bx) = D_{x_k} F(x^i, m^N_\bx)
    \quad \text{and} \quad \tilde v^{i,k}_T(\bx) = D_{x_k} F(x^i, m^{N,-i}_\bx).
\]
We are then led to make the following assumptions on the data. In this more intricate setting, it turns out to be much simpler to put conditions directly on the Hamiltonian $H$, rather than the Lagrangian $L$.

\begin{assumption}\label{assump:basically_the_most_general}
    The cost functionals $F$ and $G$ are submodular in the multi-dimensional sense, and moreover
    \[
        D^2_{x_kx_\ell} F \le 0 \quad \text{and} \quad D^2_{x_k x_\ell} G \le 0 \quad \text{for all } k, \ell = 1,2,\ldots, d.
    \]
    The Hamiltonians satisfy
    \[
        D^2_{p_k p_\ell} H \ge 0 \quad \text{for all } k,\ell = 1,2,\ldots, d
    \]
    and
    \[
        D_{x_\ell} D_{p_k} H \le 0, \quad D^2_{x_k x_\ell} H \ge 0
        \quad \text{for all }  k \ne \ell.
    \]    
\end{assumption}

We have now identified sets of assumptions for which the main estimate in Proposition \ref{prop.mainest} continues to hold when $d > 1$. The result about quantitative convergence to the selected potential MFG equilibrium holds just as when $d = 1$, with an almost identical proof. We summarize the discussion above with the following theorem.

\begin{thm} \label{thm.main.d>1}
   We make Assumption \ref{assump.regularity} on the regularity of the data, and we assume in addition that either 
   \begin{enumerate}[(a)]
       \item $F$ and $G$ satisfy Assumption \ref{assump:FG_multid} and $L$ takes the separated form in Assumption \ref{assump:separated_Lagrangian}, or
       \item $F$, $G$ and $H$ satisfy Assumption \ref{assump:basically_the_most_general}.
   \end{enumerate}
   Then the convergence statement in Theorem \ref{thm.main} holds with the convergence rate $C r_N$, where the constant $C > 0$ is as in the statement of that theorem, and
    \begin{align*}
        r_N = 
        \begin{cases}
            N^{-1/2} & d = 2,3,
            \\
            N^{-1/2} \log(1+ N) & d = 4,
            \\
            N^{-2/d} & d > 4.
        \end{cases}
    \end{align*}
\end{thm}

\begin{proof}
    The main difference in the multi-dimensional setting is with the verification of the stability estimates in Proposition \ref{prop.mainest}, which, as discussed above, can be shown to hold under each of the above sets of assumptions. The rest of the proof then proceeds exactly as in Section \ref{sec:convergence_proof}, with the exception that, in controlling \eqref{carmona.est}, the estimates from \cite{FG} depend on dimension. Because the relevant measures belong to $\mcl P_{p}(\Rd)$ with $p > 4$, the resulting rate of convergence in \eqref{synchronouscoupling.est} is exactly as stated above.
\end{proof}

Consider now the test case
\[
    H(x,p) = \frac{1}{2} \langle A(x) p, p \rangle + B(x)
    \quad \Leftrightarrow \quad L(x,a) = \frac{1}{2} \langle A(x)^{-1}a, a \rangle - B(x),
\]
where $A = (A^{k\ell})_{k, \ell = 1}^d$ and $B$ are smooth and bounded and $A(x)$ is a positive definite symmetric matrix, bounded from below uniformly in $x$. Then the conditions on the Hamiltonian in Assumption \ref{assump:basically_the_most_general} are met if 
\begin{enumerate}[(a)]
    \item $A^{k\ell}(x)$ is constant in $x$ whenever $k \ne \ell$,
    \item For all $j,k, \ell \in \{1,2,\ldots, d\}$, $A^{jj}_{x_k x_\ell} \ge 0$,
    \item For all $k, \ell \in \{1,2,\ldots, d\}$, $B_{x_k, x_\ell} \ge 0$ and $A^{k \ell} \ge 0$.
\end{enumerate}
Observe that these conditions need not hold for a general positive definite matrix $A$, even if it is constant in $x$, for example, if $d = 2$ and
\[
    A(x) = \begin{pmatrix} 2 & -1 \\ -1 & 2 \end{pmatrix}.
\]
On the other hand, the matrices $A$ and $A^{-1}$ can be simultaneously diagonalized after a change of basis, and so, being positive, will have positive entries on the diagonal. This makes it clear that Assumption \ref{assump:basically_the_most_general} can be further generalized by allowing for a change of basis; indeed, the concept of submodularity for the cost functionals $F$ and $G$ is dependent on the choice of a coordinate basis. 

Although one can imagine generalizing the conditions in Assumption \ref{assump:basically_the_most_general} even further to take such transformations into account, we do not pursue this here. Indeed, we expect that the resolution of Conjecture \ref{conj.main} in the most generality, even outside of such assumptions of submodular type, will require new techniques.

\bibliographystyle{acm}
\bibliography{gms_selection}
\end{document}